\documentclass[11pt,a4paper]{article}

\usepackage[margin=1.1in]{geometry}
\usepackage{amsmath,amssymb,amsfonts,amsthm}
\usepackage{xcolor}
\usepackage{booktabs,placeins}
\usepackage{authblk}
\usepackage[numbers,sort&compress]{natbib}
\usepackage{caption}
\usepackage[colorlinks,linkcolor=blue,citecolor=blue,urlcolor=blue]{hyperref}

\newcommand{\norm}[1]{\lVert #1\rVert}
\newcommand{\seminorm}[1]{\lvert #1\rvert}

\theoremstyle{plain}
\newtheorem{theorem}{Theorem}[section]
\newtheorem{lemma}[theorem]{Lemma}
\newtheorem{corollary}[theorem]{Corollary}
\newtheorem{assumption}{Assumption}[section]

\theoremstyle{remark}
\newtheorem{remark}{Remark}[section]

\numberwithin{equation}{section}

\begin{document}

\title{Convergence of Multigrid Methods in $L^p$- and $W^{1,p}$-norms}\date{}
\author[1]{Zhenglei Li}
\author[1]{Qigang Liang}
\author[2]{Wei Wang}
\author[1,*]{Xuejun Xu}
\affil[1]{\small School of Mathematical Sciences, Tongji University, Shanghai 200092, China and Key Laboratory of Intelligent Computing and Applications (Tongji University), Ministry of Education (2211186@tongji.edu.cn, qigang$\_$liang@tongji.edu.cn, xuxj@tongji.edu.cn)}
\affil[2]{\small SKLMS, Academy of Mathematics and Systems Science, Chinese Academy of Sciences, Beijing 100190, China (ww@lsec.cc.ac.cn)}
\maketitle

\begin{abstract}
In this paper, we present a unified convergence analysis in $L^p$ norms and
$W^{1,p}$ seminorms for $W$-cycle multigrid methods applied to
conforming finite element discretizations of the Dirichlet Laplacian on bounded convex polygonal and polyhedral domains
($d=2,3$). Under suitable smoothing assumptions, we prove that, for any
prescribed contraction factor in $(0,1)$, the number of
smoothing steps can be chosen independently of both the mesh
size $h$ and the Lebesgue exponent $p$ in the $W^{1,p}$ seminorms
for $1\leq p\leq\infty$. For finite elements of degree $r\geq2$,
the same uniformity holds in the $L^p$ norms for
$2\leq p\leq\infty$. For linear elements, a mesh-independent
choice still suffices for each fixed $2\leq p<\infty$, whereas
the sufficient number of smoothing steps in the maximum norm
involves a power of $1+|\log h|$.  To extend the multigrid convergence theory beyond the classical Hilbert space setting while accommodating limited elliptic regularity on polyhedral domains, we employ fractional powers of the discrete Laplacian and contour integral representations. Central to our analysis are discrete resolvent gradient estimates
in $L^p$ norms, uniform in both $h$ and $p$ for
$1\leq p\leq\infty$. Combining these estimates with fractional
powers of the discrete Laplacian and finite element projection
estimates, we establish the convergence theory without requiring
the smoothing operators to commute with the discrete Laplacian.
The smoothing assumptions are verified for Richardson iteration,
damped Jacobi, and damped forward Gauss--Seidel.
Numerical experiments illustrate the theoretical results.
\end{abstract}

\begin{quote}

\end{quote}

\section{Introduction}

Multigrid methods are among the most effective iterative solvers for
the large linear systems arising from finite element discretizations
of elliptic partial differential equations~\cite{Hackbusch1985}.
The basic idea of combining relaxation with coarse-grid correction
dates back to the work of Fedorenko~\cite{Fedorenko1962} on elliptic
difference equations and was further developed by
Brandt~\cite{Brandt1977} in the context of multilevel adaptive
methods for boundary value problems.
In the finite element setting, Bank and Dupont~\cite{BankDupont1981}
developed a multilevel algorithm of optimal computational complexity,
and Braess and Hackbusch~\cite{BraessHackbusch1983} established
convergence estimates for the multigrid method, including the
$V$-cycle.
Subsequently, Bramble et al.~\cite{BPWX1991} obtained convergence
estimates without elliptic regularity assumptions, and
Xu~\cite{Xu1992} developed a general framework for the analysis
of iterative methods based on space decomposition and subspace
correction.
Under suitable assumptions, the classical convergence theory
establishes mesh-independent error reduction in the energy norm
and the $L^2$ norm~\cite{Bramble1993,MR2373954}.

An important question is whether this property persists in other
$L^p$ norms and $W^{1,p}$ seminorms, particularly when pointwise
control of function values or gradients is required. Such estimates
allow algebraic errors to be controlled directly in the norms in
which finite element accuracy is sought. In the energy norm, the exact coarse-grid correction is an
orthogonal projection and is therefore nonexpansive. In other norms,
however, even the stability of this projection may depend on the mesh
size. Establishing mesh-independent convergence in these norms thus
requires a careful analysis of the interplay between smoothing and
coarse-grid correction.

Reusken established an important
foundation for understanding this norm-dependent behavior. For
standard linear finite element discretizations of one-dimensional
elliptic problems, he proved maximum-norm multigrid convergence
with a contraction bound independent of the mesh
size~\cite{MR1191136}. In subsequent work on two-dimensional elliptic problems on
smooth domains, he derived maximum-norm smoothing and
approximation estimates for damped Jacobi and damped
Gauss--Seidel relaxation. For $\nu$ pre-smoothing steps, he obtained
the two-grid bound $C\nu^{-1/2}|\log h|^2$ on sufficiently fine pairs of nested meshes in his construction~\cite[Theorem~6.1]{MR1276706}.
He also established a lower bound of order $|\log h|$ for
the maximum norm of the two-grid error-propagation operator
with a fixed number of smoothing steps. As pointed out by
Reusken~\cite[p.~386]{MR1276706}, the second logarithmic
factor in his upper bound may be due to the method of proof.
It is therefore natural to ask whether a single logarithmic
factor suffices in the two-grid upper bound and whether the
logarithmic lower bound persists for the full multigrid
$W$-cycle, where the coarse-grid problem is solved recursively. More generally, these results raise the question of whether
mesh-independent multigrid convergence can be established
in a wider range of $L^p$ norms and $W^{1,p}$ seminorms,
and whether the number of smoothing steps required for
contraction can be chosen independently of the Lebesgue
exponent $p$.

Motivated by these questions, we develop a unified convergence
analysis of the multigrid $W$-cycle for conforming finite element
discretizations of the Dirichlet Laplacian on bounded convex
polygonal and polyhedral domains in dimensions two and three.
We consider stationary linear smoothers satisfying two estimates
formulated solely in terms of $L^1$ and $L^\infty$ norms. Under these assumptions, we prove that,
for any prescribed contraction factor $0<\Lambda<1$, the
number of smoothing steps can be chosen independently of
both the mesh size $h$ and the Lebesgue exponent $p$ in
the $W^{1,p}$ seminorms for $1\leq p\leq\infty$.
For finite elements of degree $r\geq2$, the same uniformity
holds in the $L^p$ norms for $2\leq p\leq\infty$.
For linear elements, a mesh-independent choice still suffices
for each fixed $2\leq p<\infty$. At $p=\infty$, we reduce the
squared logarithm in Reusken's two-grid bound to a single factor
$1+|\log h|$. The same factor suffices for the full $W$-cycle
with a fixed, sufficiently large number of pre-smoothing steps.
If the smoothing operators have uniformly bounded inverses in
$L^\infty(\Omega)$, both bounds are sharp on the triangulations
of Reusken~\cite[Section~7]{MR1276706}. On these meshes the
$W$-cycle is uniformly contractive in the energy norm, while the
maximum norm of its error-propagation operator grows like
$1+|\log h|$ (see Remarks~\ref{rem:two-grid-fixed-steps}
and~\ref{rem:w-cycle-lower}).

We now give a precise statement of our main convergence result.
Let $\Omega\subset\mathbb R^d$ ($d=2,3$) be a bounded convex
polygonal or polyhedral domain and let
$V_1\subset\cdots\subset V_L\subset H_0^1(\Omega)$ be nested
conforming finite element spaces of continuous piecewise
polynomials of degree at most $r$ on simplicial meshes of
sizes $h_k$, with common shape-regularity and quasi-uniformity
constants. Assume that $h_{k-1}\simeq h_k$ for $2\leq k\leq L$.
Let $A_k:V_k\to V_k$ be the discrete Dirichlet Laplacian
defined in Subsection~\ref{subsec:notations}.
For $2\leq k\leq L$, let $S_k:V_k\to V_k$ denote the one-step
error-propagation operator of a stationary linear iteration
for $A_kz=f$ satisfying Assumption~\ref{ass:smoothing}.
For $z_0,f\in V_k$, let $\operatorname{MG}(k,z_0,f)$ denote
the approximation to $A_k^{-1}f$ obtained by applying one
multigrid $W$-cycle with initial guess $z_0$, using $\nu_j$
pre-smoothing steps and no post-smoothing on each level
$2\leq j\leq k$. The algorithm is described in detail in
Section~\ref{section 4}.

To describe the dependence of the required number of smoothing
steps on the mesh size and the Lebesgue exponent $p$, we
introduce the following quantities. First, choose $\alpha_0\in(0,1)$ strictly smaller than the
H\"older exponent in the estimates for the first and mixed
derivatives of the Dirichlet Green's
function~\cite[Proposition~4.1]{MR4748207}.
To account for the limited elliptic regularity on polygonal
and polyhedral domains, we define
\begin{equation}\label{eq:regularity-function}
 s(p)=
 \begin{cases}
   1,&1\leq p\leq2,\\
   \alpha_0+2(1-\alpha_0)/p,&2<p\leq\infty,
 \end{cases}
\end{equation}
with the convention $1/\infty=0$. Next, to characterize the logarithmic factors arising in
the finite element approximation estimates, let
\[
 \ell_{r,h}=
 \begin{cases}
  1+|\log h|,&r=1,\\
  1,&r\geq2,
 \end{cases}
 \qquad
 m_{p,h}=\min\{p,\ell_{r,h}^{\,1-2/p}\},
 \qquad 2\leq p\leq\infty.
\]
On level $k$, we write $m_{p,k}=m_{p,h_k}$.
In particular, $m_{2,k}=1$ and
$m_{\infty,k}=\ell_{r,h_k}$.
For the gradient estimates, let $p'$ denote the conjugate
exponent of $p$ and define, for $t\geq1$,
\[
 \mu_{p,k}(t)=
 \begin{cases}
  \min\{m_{p',k},(1+\log t)^{2/p-1}\},
       &1\leq p<2,\\
  1,&2\leq p\leq\infty.
 \end{cases}
\]
For elements of degree $r\geq2$, both $m_{p,k}$ and
$\mu_{p,k}(t)$ are identically one in their respective
ranges of $p$.

\begin{theorem}[Convergence of the multigrid $W$-cycle]
\label{theorem main multigrid}
Under the preceding assumptions, there exists a constant
$C\geq1$ such that the following assertions hold for every
$0<\Lambda<1$. Let $2\leq k\leq L$, $z_0,f\in V_k$,
and $\tilde z=A_k^{-1}f$.

\begin{enumerate}
\item[(i)] For $2\leq p\leq\infty$, if
\begin{equation}\label{main theorem Lp conditions}
 \nu_j\geq
 \left(\frac{C m_{p,j}}{\Lambda}\right)^{2/(1+s(p))},
 \qquad 2\leq j\leq k,
\end{equation}
then
\begin{equation}\label{main theorem Lp}
 \norm{\tilde z-\operatorname{MG}(k,z_0,f)}_{L^p(\Omega)}
 \leq\Lambda\norm{\tilde z-z_0}_{L^p(\Omega)}.
\end{equation}

\item[(ii)] For $1\leq p\leq\infty$, if
\begin{equation}\label{main theorem W1p conditions}
 \nu_j\geq
 \left(\frac{C\mu_{p,j}(\Lambda^{-1})}{\Lambda}\right)^{2/s(p)},
 \qquad 2\leq j\leq k,
\end{equation}
then
\begin{equation}\label{main theorem W1p}
 \seminorm{\tilde z-\operatorname{MG}(k,z_0,f)}_{W^{1,p}(\Omega)}
 \leq\Lambda\seminorm{\tilde z-z_0}_{W^{1,p}(\Omega)}.
\end{equation}
\end{enumerate}
\end{theorem}
Here and below, $C$ denotes a generic positive constant whose
value may differ at each occurrence. Unless otherwise specified,
$C$ is independent of $h$, $k$, $L$, $p$, $\nu$, $\Lambda$ and
$\lambda$. When necessary, we use subscripts to indicate the dependence
of $C$ on specific parameters, as in $C_p$ and $C_\theta$. Moreover, we use $c_1\simeq c_2$ to denote $Cc_1\leq c_2\leq Cc_1$.

For elements of degree $r\geq2$, we have $m_{p,j}=1$ and
$s(p)\geq\alpha_0$. Hence, condition
\eqref{main theorem Lp conditions} is satisfied whenever
\[
 \nu_j\geq(C/\Lambda)^{2/(1+\alpha_0)},
 \qquad 2\leq j\leq k,
\]
uniformly for $2\leq p\leq\infty$.
For linear elements, $m_{p,j}\leq p$ for every finite $p\geq2$,
so that a mesh-independent choice of smoothing steps still
suffices for each fixed $p$. At $p=\infty$, however,
$m_{\infty,j}=1+|\log h_j|$. For fixed $\Lambda$, the
right-hand side of \eqref{main theorem Lp conditions}
therefore grows like $(1+|\log h_j|)^{2/(1+\alpha_0)}$. 

For convergence in the $W^{1,p}$ seminorms, the number of
smoothing steps can be chosen independently of both $h$ and
$p$, regardless of the polynomial degree. Indeed, for
$1\leq p<2$, we have $s(p)=1$ and
\[
 \mu_{p,j}(\Lambda^{-1})
 \leq 1+\log(\Lambda^{-1})
 \leq C_{\alpha_0}\Lambda^{1-1/\alpha_0},
\]
whereas for $2\leq p\leq\infty$, we have
$\mu_{p,j}(\Lambda^{-1})=1$ and $s(p)\geq\alpha_0$.
Consequently, \eqref{main theorem W1p conditions} holds
for all $1\leq p\leq\infty$ whenever
\[
 \nu_j\geq(C/\Lambda)^{2/\alpha_0},
 \qquad 2\leq j\leq k.
\]

To establish the smoothing and approximation properties
required in the proof of Theorem~\ref{theorem main multigrid},
we rely on the stability of finite element projections and
resolvent estimates for the continuous and discrete Laplacians. Diening, Storn, and
Tscherpel~\cite{MR4320894} proved $L^p$ and $W^{1,p}$ stability
of the $L^2$-projection under suitable mesh grading conditions.
On convex polygonal and polyhedral domains, the pointwise
gradient estimate of Diening, Rolfes, and Salgado~\cite{MR4748207}
yields $W^{1,p}$ stability of the Ritz projection for
$1<p\leq\infty$. Drelichman and Dur\'an~\cite{MR5022107}
proved the corresponding endpoint estimate ($p=1$) in weighted
$W^{1,1}$ spaces.

For the discrete resolvent, Bakaev, Crouzeix, and
Thom\'ee~\cite{MR2293252} obtained maximum-norm bounds in one
and two dimensions under mesh conditions weaker than
quasi-uniformity. On convex polyhedra, Leykekhman and
Vexler~\cite{MR3470741} derived a maximum-norm bound with a
logarithmic mesh factor. On polygonal and polyhedral domains,
including nonconvex ones, Li~\cite{MR3854049,Li2022Multistep}
established analyticity of the finite element heat semigroup
and uniform $L^p$ resolvent bounds for $1\leq p\leq\infty$.
Regarding the gradient of the discrete resolvent,
Bakaev~\cite[Theorems~3.5 and~3.6]{Bakaev2004} established
$L^\infty$-to-$W^{1,\infty}$ and $W^{1,\infty}$-to-$W^{1,\infty}$
estimates for linear elements on quasi-uniform meshes of
smooth convex domains.

In this work, we establish the corresponding gradient estimates
for both the continuous and discrete resolvents on convex
polygonal and polyhedral domains over the full range
$1\leq p\leq\infty$, with constants independent of $h$ and $p$. To obtain these uniform estimates, we localize the Green's
function representation at the length scale
$(1+|\lambda|)^{-1/2}$ associated with the resolvent
parameter $\lambda$.
As a consequence, we also establish stability and
best-approximation estimates for the parameter-dependent Ritz
projection in $W^{1,p}$ seminorms, uniformly in $h$, $p$, and
$\lambda$ outside a fixed sector about the positive real axis. Moreover, the discrete resolvent gradient
estimates allow us to derive the $W^{1,p}$ smoothing property
from the $L^1$ and $L^\infty$ bounds in
Assumption~\ref{ass:smoothing}. In particular, without assuming
that $S_k$ commutes with $A_k$, we prove that
\begin{equation*}
 \norm{\nabla S_k^\nu v_k}_{L^p(\Omega)}
 +h_k\sqrt{\nu}\,\norm{A_kS_k^\nu v_k}_{L^p(\Omega)}
 \leq C\norm{\nabla v_k}_{L^p(\Omega)},
 \qquad 1\leq p\leq\infty.
\end{equation*}
The proof combines an estimate for the change in the error
over $m$ smoothing steps with a dyadic summation argument
based on the identity $S_k^m-S_k^{2m}=S_k^m(I-S_k^m)$.

For the approximation property, we derive a gradient duality
estimate for the error after exact coarse-grid correction,
without logarithmic loss at either endpoint.
By Galerkin orthogonality, the duality argument involves the
difference between the fine- and coarse-grid Ritz projections
of a regularized Green's function. The gradient of this
difference is uniformly bounded in $L^1(\Omega)$.
Furthermore, to accommodate the limited elliptic regularity
on polygonal and polyhedral domains, we employ fractional
powers of the discrete Laplacian and Stein's interpolation
theorem to obtain the approximation estimate with the
exponent $s(p)$ for $2<p<\infty$.

The remainder of the paper is organized as follows. Section~\ref{section 2} fixes the notation and collects some technical results used throughout the analysis, including elliptic regularity, the stability of the $L^2$-projection and Ritz projection, and finite element error estimates. Section~\ref{section 3} states the continuous and discrete resolvent gradient estimates and derives the fractional-power bounds needed later. Section~\ref{section 4} establishes the smoothing and
approximation properties and uses them to prove two-grid
contraction and, in turn, Theorem~\ref{theorem main multigrid}. Section~\ref{section 5} presents numerical experiments for the $W$-cycle multigrid method.
Appendices~\ref{appendix:Estimates for regularized Green's function}--\ref{app:ritz-interpolation}
contain auxiliary proofs. In Appendix~\ref{app:other-smoothers},
we verify Assumption~\ref{ass:smoothing} for Richardson iteration,
damped Jacobi, and damped forward Gauss--Seidel.

\section{Preliminaries}\label{section 2}

\subsection{Notation}\label{subsec:notations}
Let $\Omega\subset\mathbb R^d$ ($d=2,3$) be a bounded convex polygonal
or polyhedral domain, and let $D\subset\Omega$ be a subdomain. All
function spaces are complex-valued. For $1\leq p\leq\infty$, let $p'$
denote the conjugate exponent:
\begin{equation}\label{eq:conjugate-exponent}
 \frac1p+\frac1{p'}=1,\qquad \frac1\infty:=0.
\end{equation}
For a nonnegative integer $m$, $W^{m,p}(D)$ and $L^p(D)$  denote the usual
Sobolev space and Lebesgue space; see \cite{MR2424078}. We write
$H^m(D)=W^{m,2}(D)$ and $L^p(D)=W^{0,p}(D)$.
The $L^2$ inner product on $D$ is defined by
\[
(u,v)_D=\int_Du\overline v\,\mathrm dx.
\]
For simplicity, the same notation denotes the $L^p$--$L^{p'}$ pairing. The subscript is omitted when $D=\Omega$. For a Banach space $X$, $X'$ denotes its dual space.

For $1\leq p\leq\infty$,
we use $W_0^{1,p}(\Omega)$ to denote the zero-trace subspace of
$W^{1,p}(\Omega)$. Gradients and Hessians are measured with the Euclidean and Frobenius norms, respectively. Let $(X_0,X_1)$ be a compatible couple of Banach spaces.
For $t>0$ and $v\in X_0+X_1$, define
\[
 K(t,v;X_0,X_1)
 =\inf_{\substack{v=v_0+v_1\\ v_0\in X_0,\;v_1\in X_1}}
   \bigl(\norm{v_0}_{X_0}+t\norm{v_1}_{X_1}\bigr).
\]
For $0<\eta<1$, we equip the real interpolation space
$(X_0,X_1)_{\eta,1}$ with the unnormalized norm (see \cite[Section~3.1]{MR482275})
\[
 \norm{v}_{(X_0,X_1)_{\eta,1}}
 =\int_0^\infty t^{-\eta}K(t,v;X_0,X_1)\,\frac{\mathrm dt}{t}.
\]

Set $V=H_0^1(\Omega)$ and
\[
 a(v,w)=\int_\Omega\nabla v\cdot\nabla\overline w\,\mathrm dx .
\]
On $V$, the energy norm coincides with the $H^1$ seminorm,
\begin{equation*}
 \norm{v}_a:=a(v,v)^{1/2}
 =\seminorm{v}_{H^1(\Omega)}=\norm{\nabla v}_{L^2(\Omega)}.
\end{equation*}
We write $\norm{\cdot}_{a\to a}$ for the induced operator norm.
The pairing $a(v,w)$ also extends to $v\in W_0^{1,p}(\Omega)$
and $w\in W_0^{1,p'}(\Omega)$.
Let $\mathcal T_h$ be a shape-regular, quasi-uniform simplicial mesh.
For a fixed integer $r\geq1$, let $V_h\subset V$ consist of continuous
piecewise polynomials of degree at most $r$ with zero boundary values.
Write $A=-\Delta$ for the Dirichlet Laplacian. We use its consistent
realizations on $L^p(\Omega)$, with the extension on $L^1(\Omega)$
specified in Subsection~\ref{subsec:continuous-resolvent}.
Correspondingly, define the discrete Laplacian $A_h:V_h\to V_h$ and the $L^2$-orthogonal
projection $Q_h:L^2(\Omega)\to V_h$ by
\[
 (A_hv_h,w_h)=a(v_h,w_h),\qquad (Q_hv,w_h)=(v,w_h),
 \qquad w_h\in V_h.
\]
The second identity extends $Q_h$ to $L^1(\Omega)$, since $V_h\subset L^\infty(\Omega)$.
For $\lambda$ outside the spectrum of $A_h$, define the Ritz projection
$P_{h,\lambda}:W_0^{1,1}(\Omega)\to V_h$ by
\[
 \lambda(P_{h,\lambda}v,w_h)-a(P_{h,\lambda}v,w_h)
 =\lambda(v,w_h)-a(v,w_h),\qquad w_h\in V_h .
\]
We abbreviate $P_{h,0}$ to $P_h$ and use the open sector
$\Sigma_\theta=\{z\in\mathbb C\setminus\{0\}:|\arg z|<\theta\}$ for $0<\theta<\pi$.
Let $\Pi_h^r:W_0^{1,1}(\Omega)\to V_h$ be the boundary-preserving
Scott--Zhang operator of degree $r$; see \cite{ScottZhang90}.
We write $\mathcal R(\lambda)=(\lambda I-A)^{-1}$ and
$\mathcal R_h(\lambda)=(\lambda I-A_h)^{-1}$ whenever the respective
resolvent exists. Fractional and complex powers of $A_h$ are defined
by its $L^2$ spectral decomposition, using the real logarithm on
its positive eigenvalues.

Crouzeix and Thom\'ee~\cite{CrouzeixThomee1987} studied the
$L^p$ and $W^{1,p}$ stability of the $L^2$-projection.
For linear elements, Bramble, Pasciak, and
Steinbach~\cite{BramblePasciakSteinbach2002} proved $H^1$ stability
under local mesh conditions. Here we need bounds uniform in $p$
for both $Q_h$ and $P_h$. We derive them from
\cite{MR4320894} for the $L^2$-projection and
\cite{MR4748207,MR5022107} for the gradient of the Ritz projection.
\begin{lemma}[Uniform stability  in $p$]\label{lemma stability}
    Let the $L^2$-projection $Q_h$ and Ritz projection $P_h$ be defined as above. Then we have for every $1\leq p\leq\infty$,
\begin{subequations}
\begin{align}\label{Lp stability of Qh}
\norm{Q_hv}_{L^p(\Omega)}&\leq C \norm{v}_{L^p(\Omega)},\quad  v\in L^p(\Omega),\\ \label{nabla Lp stability of Qh}
  \norm{\nabla Q_h v}_{L^p(\Omega)}&\leq C \norm{\nabla v}_{L^p(\Omega)}, \quad  v\in W_0^{1,p}(\Omega)
\end{align}    
\end{subequations}
and
\begin{subequations}
\begin{align}
\label{Lp stability of Rh}
\norm{P_hv}_{L^{\infty}(\Omega)}&\leq C \ell_{r,h}\norm{v}_{L^{\infty}(\Omega)},\quad v\in L^{\infty}(\Omega)\cap H_0^1(\Omega),\\
\label{nabla Lp stability of Rh}
\norm{\nabla P_hv}_{L^p(\Omega)}
&\leq C\norm{\nabla v}_{L^p(\Omega)},
\qquad v\in W_0^{1,p}(\Omega),
\end{align}    
\end{subequations}
where $\ell_{r,h}$ was defined in the introduction.
\end{lemma}
\begin{proof}
For the $L^p$-stability of $Q_h$, we use
\cite[Theorem~4.14(i)]{MR4320894} with unit weight. On the quasi-uniform mesh, one may choose a constant mesh-size function in view of \cite[Definition~4.9]{MR4320894},
so both grading parameters can be taken to be one in \cite[Theorem~4.14(i)]{MR4320894}, which gives
\begin{equation*}
 \norm{Q_hv}_{L^p(\Omega)}\leq C \norm{v}_{L^p(\Omega)},\quad \forall v\in L^p(\Omega) .  
\end{equation*}
Interpolating between $p=1$ and $p=\infty$ gives
\eqref{Lp stability of Qh} with a constant independent of $p$.
To prove \eqref{nabla Lp stability of Qh}, we use
$Q_h\Pi_h^r v=\Pi_h^r v$, the inverse inequality
\cite[Lemma~12.1]{ErnGuermond2021}, and the local
Scott--Zhang estimates \cite[(4.3)]{ScottZhang90} to obtain
\begin{align*}
 \norm{\nabla Q_hv}_{L^p(\Omega)}
 &\leq \norm{\nabla\Pi_h^r v}_{L^p(\Omega)}
       +Ch^{-1}\norm{Q_h(v-\Pi_h^r v)}_{L^p(\Omega)}\\
 &\leq C\norm{\nabla v}_{L^p(\Omega)}.
\end{align*}

Next we consider the stability of $P_h$. For convex polyhedra and $r\geq2$,
\cite[Theorem~5.1]{MR4166450} gives maximum-norm Ritz stability
under the mesh-extension assumption, which requires that $\mathcal T_h$ extend to a quasi-uniform
tetrahedral mesh of a larger convex domain containing $\overline{\Omega}$. In Appendix~\ref{appendix:Estimates for regularized Green's function}, we prove \eqref{Lp stability of Rh} without this mesh-extension assumption.

To obtain \eqref{nabla Lp stability of Rh}, we employ the pointwise representation used in the proof of
\cite[Theorem~3.1]{MR5022107}. More precisely, combining \cite[Proposition~4.4]{MR4748207}
with the support and scaling properties of the regularized
delta function (see \cite[Lemma~2.2]{MR1804662}), we get
\[
 |\nabla P_hv(z)|
 \leq C\int_\Omega
 \frac{h^\gamma}{(h+|z-x|)^{d+\gamma}}
 |\nabla v(x)|\,\mathrm dx
 \qquad\text{for a.e. }z\in\Omega,
\]
for some fixed $0<\gamma<\alpha_0$ and all $v\in W_0^{1,1}(\Omega)$.
A direct calculation shows that the associated integral operator is
bounded on $L^1(\Omega)$ and $L^\infty(\Omega)$ uniformly in $h$.
Interpolating these endpoint bounds and applying the resulting estimate
to $|\nabla v|$, we obtain \eqref{nabla Lp stability of Rh} with a
constant independent of $h$ and $p$.
\end{proof} 

\subsection{Dirichlet regularity and Ritz approximation}
\label{subsec:regularity-stability}
We use Dirichlet regularity to bound the gradient of the Ritz error for
$A^{-1}f$. We also estimate the $L^p$ norm of fine-grid functions whose
coarse-grid Ritz projection vanishes.

\begin{lemma}\label{lemma regular estimates}
For $f\in L^p(\Omega)$, the Dirichlet solution operator $A^{-1}$
satisfies
\begin{align}
 \norm{A^{-1}f}_{W^{1,p}(\Omega)}
 &\leq C\norm{f}_{L^p(\Omega)},
 &&1\leq p\leq\infty, \label{W1p regularity}\\
 \norm{A^{-1}f}_{W^{2,p}(\Omega)}
 &\leq C p'\norm{f}_{L^p(\Omega)},
 &&1<p\leq2, \label{W2p regularity result}
\end{align}
where $C$ is independent of $p$ and $p'$ is the conjugate exponent of $p$.
\end{lemma}

\begin{proof}
For each $y\in\Omega$, let $G(\cdot,y)$ be the Dirichlet Green
function for $-\Delta$ in $\Omega$ with pole at $y$. By the Green representation and the
pointwise gradient estimate in \cite[Proposition~4.1]{MR4748207}, we have, for almost every $x\in\Omega$ and any $f\in L^{\infty}(\Omega)$,
\begin{equation*}
 |\nabla A^{-1}f(x)|
 \leq \int_\Omega |\nabla_x G(x,y)|\,|f(y)|\,\mathrm dy
 \leq C\int_\Omega |x-y|^{1-d}|f(y)|\,\mathrm dy .
\end{equation*}
Extending $f$ by zero outside $\Omega$ and applying Young's
convolution inequality with the integrable kernel
$|z|^{1-d}\mathbf{1}_{\{|z|\leq\mathrm{diam}(\Omega)\}}$, we obtain
\begin{equation*}
 \norm{\nabla A^{-1}f}_{L^p(\Omega)}
 \leq C\norm{f}_{L^p(\Omega)},\qquad 1\leq p\leq\infty.
\end{equation*}
Then \eqref{W1p regularity} follows from the zero-trace Poincar\'e inequality with the constant independent of $p$. For $p<\infty$, the estimate extends to all
$f\in L^p(\Omega)$ by density.

With \eqref{W1p regularity} in hand, to prove \eqref{W2p regularity result}, it suffices to control the second derivatives.
Since $\Omega$ is convex, the $H^2$ regularity estimate
\cite[Theorem~3.2.1.2]{MR775683} gives the $L^2$ boundedness of
$\partial_i\partial_j A^{-1}$ for $1\leq i,j\leq d$.
Each of these operators is also of weak type $(1,1)$ by
\cite[Theorem~4.1]{DuongEtAl2013Hardy}, since $\Omega$ is
simply connected and semiconvex. The Marcinkiewicz interpolation theorem
\cite[Part~III, Theorem~1.1]{KhavinNikolskij1991}, applied
with $p_0=2$, gives
\begin{equation*}
\norm{\partial_i\partial_j A^{-1}f}_{L^p(\Omega)}
 \leq C p'\norm{f}_{L^p(\Omega)},\qquad 1<p\leq2.
\end{equation*}
Summing over $i,j$ proves
\eqref{W2p regularity result}.
\end{proof}

\begin{corollary}
For $1<p\leq2$ and $f\in L^p(\Omega)$,
\begin{equation}\label{eq:ritz-source-gradient}
 \norm{\nabla(I-P_h)A^{-1}f}_{L^p(\Omega)}
 \leq Chp'\norm{f}_{L^p(\Omega)}.
\end{equation}
Moreover, for $2\leq p\leq\infty$ and $v\in W_0^{1,p}(\Omega)$,
\begin{equation}\label{approximation 1}
 \norm{(I-P_h)v}_{L^p(\Omega)}
 \leq Chm_{p,h}
       \norm{\nabla v}_{L^p(\Omega)}.
\end{equation}
The constant $C$ is independent of $h$ and $p$.
\end{corollary}

\begin{proof}
For $u=A^{-1}f$, the Ritz stability estimate
\eqref{nabla Lp stability of Rh} and the Scott--Zhang approximation
estimate \cite[(4.3)]{ScottZhang90} give
\[
 \norm{\nabla(u-P_hu)}_{L^p(\Omega)}
 \leq C\norm{\nabla(u-\Pi_h^r u)}_{L^p(\Omega)}
 \leq Ch\norm{D^2u}_{L^p(\Omega)}.
\]
Then \eqref{eq:ritz-source-gradient} follows from
\eqref{W2p regularity result}.

For $2\leq p\leq\infty$ and $w\in C_c^\infty(\Omega)$, Galerkin
orthogonality gives
\begin{equation*}
 |((I-P_h)v,w)|
 = |a(v,(I-P_h)A^{-1}w)|
 \leq \norm{\nabla v}_{L^p(\Omega)}
      \norm{\nabla(I-P_h)A^{-1}w}_{L^{p'}(\Omega)}.
\end{equation*}
For $p<\infty$, \eqref{eq:ritz-source-gradient} with exponent $p'$
bounds the last factor by $Chp\norm{w}_{L^{p'}(\Omega)}$.

To obtain the other bound, we use the endpoint estimate
\begin{equation*}
 \norm{\nabla(I-P_h)A^{-1}f}_{L^1(\Omega)}
 \leq Ch\ell_{r,h}\norm{f}_{L^1(\Omega)},
 \qquad f\in L^1(\Omega),
\end{equation*}
proved in Lemma~\ref{lem:ritz-source-gradient-L1} of
Appendix~\ref{appendix:Estimates for regularized Green's function}.
Interpolating this estimate with the $p=2$ case of
\eqref{eq:ritz-source-gradient} by the Riesz--Thorin theorem
and applying the result to $w$, we obtain
\begin{equation*}
 \norm{\nabla(I-P_h)A^{-1}w}_{L^{p'}(\Omega)}
 \leq Ch\ell_{r,h}^{\,1-2/p}\norm{w}_{L^{p'}(\Omega)},
 \qquad 2\leq p\leq\infty,
\end{equation*}
where $C$ is independent of $p$ and $h$. Thus, taking
the supremum in the duality estimate over $w\in C_c^\infty(\Omega)$
with $\norm{w}_{L^{p'}(\Omega)}\leq1$ yields \eqref{approximation 1} by density.
\end{proof}

\subsection{Estimates for regularized Green's functions}\label{subsec:green-functions}
For $T_0\in\mathcal T_h$ and $x_0\in T_0$, choose a real-valued regularized
Dirac function $\delta^h_{x_0}\in C_c^{\infty}(T_0)$ satisfying
\begin{equation}\label{eq:property of delta}
(q,\delta_{x_0}^h)_{T_0}=q(x_0)\quad\forall q\in\mathbb P_r(T_0), \qquad \norm{\delta_{x_0}^h}_{W^{m,\infty}(T_0)}\leq C h^{-(d+m)},\quad m=0,1,\ldots.    
\end{equation}
In particular, $(v_h,\delta_{x_0}^h)=v_h(x_0)$ and $(\partial_jv_h,\delta_{x_0}^h)=\partial_jv_h(x_0)$ on $T_0$ for any $v_h\in V_h$ and $1\leq j\leq d$. 

Set $g_0^{x_0}:=A^{-1}\delta_{x_0}^h$. For $j=1,\ldots,d$, let $g_{1,j}^{x_0}:=A^{-1}\partial_j\delta_{x_0}^h$. When no confusion can arise, we write $g_1^{x_0}$ for $g_{1,j}^{x_0}$
and $g_i$ for $g_i^{x_0}$ ($i=0,1$).

We next estimate the finite element errors for $g_0$ and $g_1$ in the
$W^{1,1}(\Omega)$ seminorm. These estimates also hold when
$\delta_{x_0}^h$ is defined on the fine mesh and the Ritz projection
is taken on the coarser mesh. A detailed proof is left in
Appendix~\ref{appendix:Estimates for regularized Green's function}.
\begin{lemma}\label{lemma finite element approximation of regularized Green's functions}
Let $\mathcal T_H$ be a shape-regular quasi-uniform mesh with $ch\leq H\leq c^{-1}h$ and $0<c<1$. For the functions $g_0$ and $g_1$ defined using the fine-mesh source $\delta_{x_0}^h$,
\begin{equation}\label{eq:green-ritz-errors}
 \norm{\nabla(g_0-P_Hg_0)}_{L^1(\Omega)}\leq Ch\ell_{r,h},
 \qquad
 \norm{\nabla(g_1-P_Hg_1)}_{L^1(\Omega)}\leq C .
\end{equation}
The constants are independent of $h,H,x_0$.
\end{lemma}

\section{Continuous and discrete resolvent estimates}\label{section 3}
We begin with the continuous resolvent estimates. We then derive
$L^p$ and gradient bounds for the discrete resolvent and apply them
to the parameter-dependent Ritz projection and fractional powers of $A_h$.

\subsection{Continuous resolvent estimates}\label{subsec:continuous-resolvent}
The detailed proof of the following theorem is given in
Appendix~\ref{appendix:continuous-resolvent}.
On $L^1(\Omega)$ the resolvent denotes the bounded extension of the
$L^2$ resolvent from $L^1(\Omega)\cap L^2(\Omega)$.

\begin{theorem}\label{theorem resolvent gradient}
Let $0<\theta<\pi/2$ and $\lambda\in\mathbb C\setminus\Sigma_\theta$. For $1\leq p\leq\infty$,
\begin{align}
 \norm{\nabla\mathcal R(\lambda)v}_{L^p(\Omega)}
 &\leq C_\theta (1+|\lambda|)^{-1/2}\norm{v}_{L^p(\Omega)},
 &&v\in L^p(\Omega),\label{resolvent gradient 1}\\
 \norm{\mathcal R(\lambda)v}_{W^{1,p}(\Omega)}
 &\leq C_\theta(1+|\lambda|)^{-1}\norm{v}_{W^{1,p}(\Omega)},
 &&v\in W_0^{1,p}(\Omega).\label{con 1,p to 1,p}
\end{align}
In addition, for $1\le p\leq2$,
\begin{equation}\label{con 2,p to 1,p}
 \norm{\mathcal R(\lambda)v}_{W^{2,p}(\Omega)}
 \leq C_{\theta}(1+|\lambda|)^{-1/2}\norm{\nabla v}_{L^p(\Omega)},
 \qquad v\in W_0^{1,p}(\Omega).
\end{equation}
The above constants are all independent of $p$ and $\lambda$.
\end{theorem}

\subsection{Discrete \texorpdfstring{$L^p$}{Lp} resolvent estimates}
For earlier discrete resolvent estimates in one dimension and
maximum-norm estimates on smooth convex domains, see Crouzeix,
Larsson, and Thom\'ee~\cite{MR1242058} and Bakaev, Thom\'ee,
and Wahlbin~\cite{MR1986795}, respectively. The following lemma
specifies the range of $\lambda$ needed below.
\begin{lemma}\label{lemma:discrete resolvent estimate}
Let $\Omega\subset\mathbb R^d$ ($d=2,3$) be a bounded convex polygonal or polyhedral domain. For any $\theta\in(0,\pi/2)$, there exists $\kappa>0$, independent of $h$ and $p$, such that
\begin{equation}\label{discrete res Linfty}
 \norm{\mathcal R_h(\lambda)v_h}_{L^p(\Omega)}
 \leq \frac{C_{\theta}}{1+|\lambda|}\norm{v_h}_{L^p(\Omega)},
 \qquad 1\leq p\leq\infty,
\end{equation}
for every $v_h\in V_h$ and
$\lambda\in(\mathbb C\setminus\Sigma_{\theta})\cup\{z\in\mathbb C:|z|\leq\kappa^{-1}\}\cup\{z\in\mathbb C:|z|\geq\kappa h^{-2}\}$.
\end{lemma}

\begin{proof}
We first establish the uniform operator bounds
\begin{equation*}
 \norm{A_h^{-1}v_h}_{L^p(\Omega)}\leq C_1\norm{v_h}_{L^p(\Omega)},
 \qquad
 \norm{A_hv_h}_{L^p(\Omega)}\leq C_2h^{-2}\norm{v_h}_{L^p(\Omega)},
 \qquad 1\leq p\leq\infty,
\end{equation*}
with constants $C_1,C_2>0$ independent of $h$ and $p$.
For the first bound, the identity $A_h^{-1}v_h=P_hA^{-1}v_h$, the Poincar\'e inequality, the Ritz gradient stability
\eqref{nabla Lp stability of Rh}, and \eqref{W1p regularity} yield
\begin{equation*}
 \norm{A_h^{-1}v_h}_{L^p(\Omega)}
 \leq C\norm{\nabla P_hA^{-1}v_h}_{L^p(\Omega)}
 \leq C\norm{\nabla A^{-1}v_h}_{L^p(\Omega)}
 \leq C_1\norm{v_h}_{L^p(\Omega)}.
\end{equation*}
For the second bound, testing with
any $f\in L^{p'}(\Omega)$ and using \eqref{Lp stability of Qh} and the inverse inequality, we obtain
\begin{align*}
 |(A_hv_h,f)|
 &=|a(v_h,Q_hf)|
 \leq \norm{\nabla v_h}_{L^p(\Omega)}\norm{\nabla Q_hf}_{L^{p'}(\Omega)}\\
 &\leq Ch^{-2}\norm{v_h}_{L^p(\Omega)}\norm{Q_hf}_{L^{p'}(\Omega)}
 \leq C_2h^{-2}\norm{v_h}_{L^p(\Omega)}\norm{f}_{L^{p'}(\Omega)}.
\end{align*}
Taking the supremum over $\norm{f}_{L^{p'}(\Omega)}\leq1$ proves the
bound for $A_h$.

We now fix $\kappa=\max\{2C_1,2C_2,1,\mathrm{diam}(\Omega)^2\}$ and
consider the three parameter regions in turn.

\medskip
\noindent\textit{Case 1: $|\lambda|\leq\kappa^{-1}$ or
$|\lambda|\geq\kappa h^{-2}$.}
If $|\lambda|\leq\kappa^{-1}$, then
$\norm{\lambda A_h^{-1}}_{L^p(\Omega)\to L^p(\Omega)}\leq C_1\kappa^{-1}\leq1/2$, so
the Neumann series for $\mathcal R_h(\lambda)=-A_h^{-1}(I-\lambda A_h^{-1})^{-1}$
gives
\begin{equation*}
 \norm{\mathcal R_h(\lambda)v_h}_{L^p(\Omega)}
 \leq 2C_1\norm{v_h}_{L^p(\Omega)}
 \leq \frac{2C_1(1+\kappa^{-1})}{1+|\lambda|}\norm{v_h}_{L^p(\Omega)}.
\end{equation*}
If $|\lambda|\geq\kappa h^{-2}$, then
$\norm{\lambda^{-1}A_h}_{L^p(\Omega)\to L^p(\Omega)}\leq C_2\kappa^{-1}\leq1/2$.
Moreover, since $h\leq\mathrm{diam}(\Omega)$ and
$\kappa\geq\mathrm{diam}(\Omega)^2$, we have $|\lambda|\geq1$ and
hence $1+|\lambda|\leq2|\lambda|$. The Neumann series for
$\mathcal R_h(\lambda)=\lambda^{-1}(I-\lambda^{-1}A_h)^{-1}$ therefore
yields
\begin{equation*}
 \norm{\mathcal R_h(\lambda)v_h}_{L^p(\Omega)}
 \leq \frac{2}{|\lambda|}\norm{v_h}_{L^p(\Omega)}
 \leq \frac{4}{1+|\lambda|}\norm{v_h}_{L^p(\Omega)}.
\end{equation*}

\medskip
\noindent\textit{Case 2: $\lambda\in\mathbb C\setminus\Sigma_\theta$
with $|\lambda|>\kappa^{-1}$.}
Since $1+|\lambda|<(1+\kappa)|\lambda|$, it suffices to show that
$\norm{\mathcal R_h(\lambda)v_h}_{L^p(\Omega)}\leq C_\theta|\lambda|^{-1}\norm{v_h}_{L^p(\Omega)}$.
Note that $-\lambda\in\Sigma_{\pi-\theta/2}$. Let $h_0>0$ (independent of
$p$) be the fixed
fine-mesh threshold in \cite[Theorem~3.1(1)(ii)]{Li2022Multistep}.

For $h<h_0$, applying \cite[Theorem~3.1(1)(ii)]{Li2022Multistep} at
$z=-\lambda$ together with \eqref{Lp stability of Qh} yields
\begin{equation*}
 \norm{\mathcal R_h(\lambda)Q_hf}_{L^q(\Omega)}
 \leq \frac{C_\theta}{|\lambda|}\norm{f}_{L^q(\Omega)},
 \qquad q\in\{1,\infty\}.
\end{equation*}
By Riesz--Thorin interpolation and $Q_hv_h=v_h$, this bound holds for
all $1\leq p\leq\infty$ with a single constant $C_\theta$ independent
of $h$ and $p$.

For $h\geq h_0$, we use the fact that $A_h$ is self-adjoint and
positive definite. Since $\lambda\notin\Sigma_\theta$, the distance from $\lambda$
to $\sigma(A_h)$ is at least $|\lambda|\sin\theta$. The spectral
theorem therefore gives
\begin{equation*}
 \norm{\mathcal R_h(\lambda)v_h}_{L^2(\Omega)}
 \leq (|\lambda|\sin\theta)^{-1}\norm{v_h}_{L^2(\Omega)}.
\end{equation*}
For these meshes, the inverse inequality and H\"older's inequality
give uniform equivalence of the $L^p(\Omega)$ norms on $V_h$
for $1\leq p\leq\infty$.
Combining these two facts completes the proof.
\end{proof}

\subsection{Discrete gradient resolvent estimates}

\begin{lemma}\label{lem discrete res}
Let $0<\theta<\pi/2$, and let $\kappa$ be as in
Lemma~\ref{lemma:discrete resolvent estimate}.
For every $1\leq p\leq\infty$, $v_h\in V_h$ and
 $\lambda\in(\mathbb C\setminus\Sigma_\theta)
 \cup\{z\in\mathbb C:|z|\leq\kappa^{-1}\}
 \cup\{z\in\mathbb C:|z|\geq\kappa h^{-2}\}$,
we have
\begin{align}
 \norm{\nabla\mathcal R_h(\lambda)v_h}_{L^p(\Omega)}
 &\leq \frac{C_\theta}{(1+|\lambda|)^{1/2}}
        \norm{v_h}_{L^p(\Omega)}
 \label{discrete res W1infty}
\end{align}
and 
\begin{align} 
 \norm{\nabla\mathcal R_h(\lambda)v_h}_{L^p(\Omega)}
 &\leq \frac{C_\theta}{1+|\lambda|}
        \norm{\nabla v_h}_{L^p(\Omega)},
 \label{discrete res W1p to W1p}
\end{align}
where the constant $C_\theta$ is independent of $h$, $p$, and $\lambda$.
\end{lemma}

The proof of Lemma~\ref{lem discrete res} is provided in
Appendix~\ref{appendix:discrete-resolvent}.

\begin{corollary}[Stability of parameter-dependent Ritz projection]
Fix $\theta\in(0,\pi/2)$. There exists a constant $C_\theta$,
independent of $h$, $\lambda$, and $p$, such that, for every
$\lambda\in\mathbb C\setminus\Sigma_\theta$,
$1\leq p\leq\infty$, and $v\in W_0^{1,p}(\Omega)$, we have
\begin{equation}\label{eq:W1p stability of parameter-dependent Ritz projection}
 \norm{\nabla P_{h,\lambda}v}_{L^p(\Omega)}
 \leq C_\theta\norm{\nabla v}_{L^p(\Omega)}
\end{equation}
and
\begin{equation}\label{eq:qausi best approximation}
 \norm{\nabla(v-P_{h,\lambda}v)}_{L^p(\Omega)}
 \leq (1+C_\theta)
       \inf_{w_h\in V_h}\norm{\nabla(v-w_h)}_{L^p(\Omega)}.
\end{equation}
For $v_h\in V_h$, we also have
\begin{equation}\label{lambda dependent stability}
 \norm{\nabla\mathcal R_h(\lambda)v_h}_{L^p(\Omega)}
 \leq C_\theta\norm{\nabla\mathcal R(\lambda)v_h}_{L^p(\Omega)}.
\end{equation}
\end{corollary}

\begin{proof}
The defining equations for $P_{h,\lambda}$ and $P_h$ give
\[
 (\lambda I-A_h)(P_{h,\lambda}v-P_hv)
 =\lambda(Q_h-P_h)v.
\]
Consequently,
\[
 P_{h,\lambda}v
 =P_hv+\lambda\mathcal R_h(\lambda)(Q_h-P_h)v.
\]
Since $(Q_h-P_h)v\in V_h$, we may apply
\eqref{discrete res W1p to W1p} to this term. Using the gradient
stability of $Q_h$ and $P_h$ from Lemma~\ref{lemma stability},
we obtain
\begin{align*}
 \norm{\nabla P_{h,\lambda}v}_{L^p(\Omega)}
 &\leq \norm{\nabla P_hv}_{L^p(\Omega)}
   +\frac{C_\theta|\lambda|}{1+|\lambda|}
    \norm{\nabla\bigl((Q_h-P_h)v\bigr)}_{L^p(\Omega)}\\
 &\leq C_\theta\norm{\nabla v}_{L^p(\Omega)}.
\end{align*}
This proves \eqref{eq:W1p stability of parameter-dependent Ritz projection}.

For any $w_h\in V_h$, the projection property gives
\[
 v-P_{h,\lambda}v=(I-P_{h,\lambda})(v-w_h).
\]
Applying \eqref{eq:W1p stability of parameter-dependent Ritz projection}
to $v-w_h$ and taking the infimum proves \eqref{eq:qausi best approximation}.
Finally, $u=\mathcal R(\lambda)v_h$ belongs to $W_0^{1,\infty}(\Omega)$
by \eqref{resolvent gradient 1} and the homogeneous boundary condition.
Its variational equation gives $\mathcal R_h(\lambda)v_h=P_{h,\lambda}u$,
so \eqref{eq:W1p stability of parameter-dependent Ritz projection}
also proves \eqref{lambda dependent stability}.
\end{proof}

We next apply the discrete resolvent estimates \eqref{discrete res Linfty}
and \eqref{discrete res W1infty} along the negative real axis to bound
fractional powers of $A_h$ on real interpolation spaces. This estimate
will be used in Section~\ref{section 4} to derive the coarse-grid
approximation property for $2<p\leq\infty$.

\begin{lemma}[Fractional powers of the discrete Laplacian]\label{lemma DAhs}
Let $1\leq p\leq\infty$ and $0<\mathrm{Re}\,\xi<1/2$. Then
\begin{equation}\label{DAhs 3}
 \norm{A_h^\xi Q_hv}_{L^p(\Omega)}
 \leq C|\sin(\pi\xi)|
 \norm{v}_{(L^p(\Omega),W_0^{1,p}(\Omega))_{2\mathrm{Re}\,\xi,1}} .
\end{equation}
The constant is independent of $h,p,\xi$.
\end{lemma}

\begin{proof}
Fix $t>0$. For $v_0\in L^p(\Omega)$,
$A_h(tI+A_h)^{-1}=I-t(tI+A_h)^{-1}$ and
\eqref{discrete res Linfty} bound
$\norm{A_h(tI+A_h)^{-1}Q_hv_0}_{L^p(\Omega)}$ by $C\norm{v_0}_{L^p(\Omega)}$.
For $v_1\in W_0^{1,p}(\Omega)$, duality gives
\[
 (A_h(tI+A_h)^{-1}Q_hv_1,\phi)=a(Q_hv_1,(tI+A_h)^{-1}Q_h\phi).
\]
By \eqref{nabla Lp stability of Qh} and \eqref{discrete res W1infty},
the absolute value is bounded by
$Ct^{-1/2}\norm{\nabla v_1}_{L^p(\Omega)}\norm{\phi}_{L^{p'}(\Omega)}$.
Taking the infimum over $v=v_0+v_1$ gives
\[
 \norm{A_h(tI+A_h)^{-1}Q_hv}_{L^p(\Omega)}
 \leq C K(t^{-1/2},v;L^p(\Omega),W_0^{1,p}(\Omega)).
\]
Applying the scalar integral identity to each eigenvalue of $A_h$
yields the Balakrishnan formula for fractional
powers~\cite{Balakrishnan1960},
\begin{equation}\label{eq:fractional-power-integral}
 A_h^\xi Q_hv=\frac{\sin(\pi\xi)}{\pi}
       \int_0^\infty t^{\xi-1} A_h(tI+A_h)^{-1}Q_hv\,\mathrm dt,
 \qquad 0<\mathrm{Re}\,\xi<1 .
\end{equation}
For $0<2\mathrm{Re}\,\xi<1$, take absolute values and substitute
$\rho=t^{-1/2}$. The resulting integral is twice the interpolation
norm in \eqref{DAhs 3}.
\end{proof}

\section{Multigrid convergence analysis}\label{section 4}
In this section, we employ the above discrete resolvent estimates to establish the smoothing and approximation properties in $L^p$ and $W^{1,p}$ norms. Combining them, we can obtain the convergence of the two-grid method, and then prove Theorem~\ref{theorem main multigrid} by induction on the mesh level.

Let $V_1\subset\cdots\subset V_L\subset V$ be the nested finite element
spaces in Theorem~\ref{theorem main multigrid}, with mesh sizes
$h_{k-1}\simeq h_k$.
We write $A_k=A_{h_k}$, $P_k=P_{h_k}$, $Q_k=Q_{h_k}$, and
$\mathcal R_k=\mathcal R_{h_k}$. A coarse function is identified with
its natural inclusion in $V_k$. The adjoint of this inclusion for the
$L^2$ inner product is $Q_{k-1}|_{V_k}$.

For $z_0,f_k\in V_k$, the $W$-cycle algorithm returns an approximate solution $ \operatorname{MG}(k,z_0,f_k)$, which approximates $A_k^{-1}f_k$ from the initial guess $z_0$.
The coarsest problem is solved exactly, i.e., 
$\operatorname{MG}(1,z_0,f_1)=A_1^{-1}f_1$. For $k\geq2$, the cycle consists of
the following steps.

\medskip
\noindent\textit{Step 1: Pre-smoothing.}
Starting from $z^{(0)}=z_0$, apply $\nu_k$ steps of a stationary
linear iteration for $A_kz=f_k$. Let $S_k:V_k\to V_k$ denote its
one-step error-propagation operator. Then
\begin{equation*}
 A_k^{-1}f_k-z^{(\nu_k)}
 =S_k^{\nu_k}(A_k^{-1}f_k-z_0).
\end{equation*}
The matrix representations of $S_k$ for Richardson iteration,
damped Jacobi, and damped forward Gauss--Seidel are given in
Appendix~\ref{subsec:other-splittings}.

\medskip
\noindent\textit{Step 2: Restriction of the residual.}
Set
\[
 f_{k-1}=Q_{k-1}(f_k-A_kz^{(\nu_k)}).
\]

\medskip
\noindent\textit{Step 3: Recursive coarse-grid solution.}
Apply two consecutive cycles to $A_{k-1}b=f_{k-1}$:
\[
 b^{(0)}=0,\qquad
 b^{(j)}=\operatorname{MG}(k-1,b^{(j-1)},f_{k-1}),\quad j=1,2.
\]

\medskip
\noindent\textit{Step 4: Coarse-grid correction.}
Set
\[
 \operatorname{MG}(k,z_0,f_k)=z^{(\nu_k)}+b^{(2)}.
\]

\subsection{Smoothing property}\label{subsec:Smoothing property}

We first specify the estimates on $S_k$ needed in the convergence
analysis. The first controls a single correction by the residual,
while the second gives stability and residual decay after $\nu$ steps.

\begin{assumption}[Smoothing property]\label{ass:smoothing}
For $2\leq k\leq L$, $q\in\{1,\infty\}$, $v_k\in V_k$ and every
integer $\nu\geq1$, we have
\begin{align}
 \norm{(I-S_k)v_k}_{L^q(\Omega)}
 &\leq Ch_k^2\norm{A_kv_k}_{L^q(\Omega)},
 \tag{S1}\label{eq:other-smoother-correction}\\
 \norm{S_k^\nu v_k}_{L^q(\Omega)}
 +\nu h_k^2\norm{A_kS_k^\nu v_k}_{L^q(\Omega)}
 &\leq C\norm{v_k}_{L^q(\Omega)},
 \tag{S2}\label{eq:other-smoother-powers}
\end{align}
where $C$ is independent of the mesh sizes, the number of levels,
$k$ and $\nu$.
\end{assumption}

We verify Assumption~\ref{ass:smoothing} for all three methods with
sufficiently small fixed damping parameters in Lemma~\ref{lem:other-powers}.
For convergence in the $W^{1,p}$ seminorm, we also need estimates
in terms of the gradient of the initial error. Since $S_k$ need not
commute with $A_k$, we first estimate the change in the error over
$\nu$ smoothing steps.

\begin{lemma}\label{lemma smoothing}
Let Assumption~\ref{ass:smoothing} hold. For $2\leq k\leq L$,
$v_k\in V_k$, every integer $\nu\geq1$, $1\leq p\leq\infty$ and
$0\leq\gamma\leq1$, we have
\begin{align}
 \norm{A_k^\gamma S_k^\nu v_k}_{L^p(\Omega)}
 &\leq C(\nu h_k^2)^{-\gamma}\norm{v_k}_{L^p(\Omega)},
 \label{smoothing}\\
 \norm{(I-S_k^\nu)v_k}_{L^p(\Omega)}
 &\leq Ch_k\sqrt{\nu}\,\norm{\nabla v_k}_{L^p(\Omega)},
 \label{eq:other-change-gradient}\\
 \norm{\nabla S_k^\nu v_k}_{L^p(\Omega)}
 +h_k\sqrt{\nu}\,\norm{A_kS_k^\nu v_k}_{L^p(\Omega)}
 &\leq C\norm{\nabla v_k}_{L^p(\Omega)}.
 \label{eq:smoothing-W1p}
\end{align}
The constant $C$ is independent of $k$, $\nu$, $p$ and $\gamma$.
\end{lemma}

\begin{proof}
By \eqref{Lp stability of Qh}, we may apply the Riesz--Thorin
theorem to $(I-S_k)A_k^{-1}Q_k$, $S_k^\nu Q_k$ and
$A_kS_k^\nu Q_k$ between $L^1(\Omega)$ and $L^\infty(\Omega)$.
Since $Q_k$ is the identity on $V_k$, both
\eqref{eq:other-smoother-correction} and \eqref{eq:other-smoother-powers}
hold with $q$ replaced by any $1\leq p\leq\infty$, uniformly in $p$.

In particular, \eqref{smoothing} holds for $\gamma=0,1$.
For $0<\gamma<1$, we use the Balakrishnan formula
\eqref{eq:fractional-power-integral} with $S_k^\nu v_k$ in place of
$Q_hv$. Writing $A_k(tI+A_k)^{-1}$ as $I-t(tI+A_k)^{-1}$ and as
$(tI+A_k)^{-1}A_k$, we obtain from \eqref{discrete res Linfty}
with $\lambda=-t$ and \eqref{eq:other-smoother-powers} that
\begin{equation*}
 \norm{A_k(tI+A_k)^{-1}S_k^\nu v_k}_{L^p(\Omega)}
 \leq C\min\{1,(t\nu h_k^2)^{-1}\}\norm{v_k}_{L^p(\Omega)}.
\end{equation*}
Splitting the integral at $t=(\nu h_k^2)^{-1}$ gives
\begin{equation*}
 \norm{A_k^\gamma S_k^\nu v_k}_{L^p(\Omega)}
 \leq C\frac{\sin(\pi\gamma)}{\pi\gamma(1-\gamma)}
       (\nu h_k^2)^{-\gamma}\norm{v_k}_{L^p(\Omega)}.
\end{equation*}
The fraction is bounded on $(0,1)$, which proves \eqref{smoothing}.

To prove \eqref{eq:other-change-gradient}, let $t=\nu h_k^2$ and
$w_k=(I+tA_k)^{-1}v_k$. We estimate $I-S_k^\nu$ on $v_k-w_k$
by stability and on $w_k$ by summing the individual corrections.
By self-adjointness, \eqref{discrete res W1infty} at $\lambda=-t^{-1}$
and \eqref{Lp stability of Qh}, we have, for $\phi\in L^{p'}(\Omega)$,
\begin{align*}
 |(A_kw_k,\phi)|
 &=|a(v_k,(I+tA_k)^{-1}Q_k\phi)|\\
 &\leq Ct^{-1/2}\norm{\nabla v_k}_{L^p(\Omega)}
                 \norm{\phi}_{L^{p'}(\Omega)}.
\end{align*}
Hence $\norm{A_kw_k}_{L^p(\Omega)}
\leq Ct^{-1/2}\norm{\nabla v_k}_{L^p(\Omega)}$.
Using $I-S_k^\nu=\sum_{j=0}^{\nu-1}S_k^j(I-S_k)$ on $w_k$,
we deduce from \eqref{eq:other-smoother-correction} and
\eqref{eq:other-smoother-powers} that
\begin{align*}
 \norm{(I-S_k^\nu)v_k}_{L^p(\Omega)}
 &\leq C\norm{v_k-w_k}_{L^p(\Omega)}
       +C\nu h_k^2\norm{A_kw_k}_{L^p(\Omega)}\\
 &\leq Ct\norm{A_kw_k}_{L^p(\Omega)}
 \leq C\sqrt t\,\norm{\nabla v_k}_{L^p(\Omega)},
\end{align*}
where we used $v_k-w_k=tA_kw_k$. This proves
\eqref{eq:other-change-gradient}.

To estimate $A_kS_k^\nu v_k$ in terms of $\nabla v_k$, we apply
\eqref{smoothing} with $\gamma=1$ to the change in the error over
$m$ steps. For every integer $m\geq1$, we have
\begin{equation}\label{eq:smoothing-difference}
 S_k^m-S_k^{2m}=S_k^m(I-S_k^m).
\end{equation}
Thus \eqref{eq:other-change-gradient} yields
\begin{align*}
 \norm{A_k(S_k^m-S_k^{2m})v_k}_{L^p(\Omega)}
 &\leq C(mh_k^2)^{-1}\norm{(I-S_k^m)v_k}_{L^p(\Omega)}\\
 &\leq C(mh_k^2)^{-1/2}\norm{\nabla v_k}_{L^p(\Omega)}.
\end{align*}
Taking $m=2^j\nu$ and summing over $j\geq0$, we obtain
\begin{equation*}
 \norm{A_kS_k^\nu v_k}_{L^p(\Omega)}
 \leq C\sum_{j=0}^\infty(2^j\nu h_k^2)^{-1/2}
        \norm{\nabla v_k}_{L^p(\Omega)}
 \leq C(\nu h_k^2)^{-1/2}\norm{\nabla v_k}_{L^p(\Omega)}.
\end{equation*}
Here $A_kS_k^{2^j\nu}v_k$ tends to zero by \eqref{smoothing}.

It remains to prove the gradient stability of $S_k^\nu$. With
$t=\nu h_k^2$, we write
\begin{equation*}
 S_k^\nu v_k=(I+tA_k)^{-1}
       \bigl(v_k+(S_k^\nu v_k-v_k)+tA_kS_k^\nu v_k\bigr).
\end{equation*}
Applying \eqref{discrete res W1p to W1p} to the first term and
\eqref{discrete res W1infty} to the other two, we have
\begin{align*}
 \norm{\nabla S_k^\nu v_k}_{L^p(\Omega)}
 &\leq C\norm{\nabla v_k}_{L^p(\Omega)}
      +Ct^{-1/2}\norm{(I-S_k^\nu)v_k}_{L^p(\Omega)}
      +Ct^{1/2}\norm{A_kS_k^\nu v_k}_{L^p(\Omega)}\\
 &\leq C\norm{\nabla v_k}_{L^p(\Omega)}
\end{align*}
by \eqref{eq:other-change-gradient} and the estimate just proved.
\end{proof}

\subsection{Approximation property}\label{subsec:Approximation Property}
In addition to the smoothing estimates of Lemma~\ref{lemma smoothing},
the two-grid convergence analysis requires approximation estimates
for the coarse-grid Ritz projection $P_{k-1}$. We begin with a gradient duality 
estimate.
\begin{lemma}\label{dual}
Let $V_H\subset V_h$ with $ch\leq H\leq c^{-1}h$ and $0<c<1$. For $v_h\in(I-P_H)V_h$ and $1\leq p\leq\infty$,
\begin{equation}\label{eq:dual-coarse-complement}
 \norm{\nabla v_h}_{L^p(\Omega)}
 \leq C\sup_{0\ne w_h\in V_h}
 \frac{|a(v_h,w_h)|}{\norm{\nabla w_h}_{L^{p'}(\Omega)}} ,
\end{equation}
where the constant $C$ is independent of $h,H$ and $p$.
\end{lemma}

\begin{proof}
For $\mathbf f\in L^1(\Omega)^d$, define $z_h\in V_h$ by
$a(z_h,w_h)=(\mathbf f,\nabla w_h)$ and set $T\mathbf f=\nabla(I-P_H)z_h$.
Fix an interior point $x_0$ of a fine element and a coordinate $i$.
With $g_1=A^{-1}\partial_i\delta_{x_0}^h$, integration by parts and Galerkin orthogonality give
\[
 \partial_i(I-P_H)z_h(x_0)
 =-a(z_h,(P_h-P_H)g_1)
 =-(\mathbf f,\nabla(P_h-P_H)g_1).
\]
Applying \eqref{eq:green-ritz-errors} on both meshes, we obtain 
\begin{equation*}
\norm{T\mathbf f}_{L^\infty(\Omega)} \leq C\norm{\mathbf f}_{L^\infty(\Omega)}.    
\end{equation*}

By Galerkin orthogonality, $T$ is self-adjoint on $L^2(\Omega)^d$.
Hence, for $\mathbf f\in L^2(\Omega)^d$, the preceding $L^\infty$ bound gives
\begin{equation*}
 \norm{T\mathbf f}_{L^1(\Omega)}
 =\sup_{\norm{\mathbf g}_{L^\infty(\Omega)}\leq 1}
       |(\mathbf f,T\mathbf g)|
 \leq C\norm{\mathbf f}_{L^1(\Omega)}.
\end{equation*}
The estimate extends to $L^1(\Omega)^d$ by density. Interpolation componentwise gives $\norm{T\mathbf f}_{L^p(\Omega)}
\leq C\norm{\mathbf f}_{L^p(\Omega)}$ uniformly for $1\leq p\leq\infty$.
For $v_h\in (I-P_H)V_h$,
$(\nabla v_h,\mathbf f)=a(v_h,(I-P_H)z_h)$.
Taking the supremum over $\norm{\mathbf f}_{L^{p'}(\Omega)}\leq1$, we obtain \eqref{eq:dual-coarse-complement}.
\end{proof}

\begin{remark}
If $v_h$ ranges over all of $V_h$, then for each $1<p<\infty$,
\eqref{eq:dual-coarse-complement} holds with a mesh-independent
constant $C_p$, by \cite[Corollary~1]{Fromm1993Green} and the Ritz
stability estimate \eqref{nabla Lp stability of Rh}.
At $p=1$ and $p=\infty$, a factor of $1+|\log h|$ may arise from
the $L^1(\Omega)$ bound for $\nabla P_hg_1$.
\end{remark}

Combining \eqref{approximation 1} with Lemma~\ref{dual} gives the
gradient estimate below for $1\leq p\leq2$. For $2<p\leq\infty$ we
also use the fractional-power estimates of Section~\ref{section 3}.

For $1\leq p\leq2$, we give a second estimate in which a free
parameter $\nu$ allows us to avoid the logarithmic dependence on
$h_k$ at $p=1$. We will later take $\nu$ to be the number of
pre-smoothing steps.

\begin{lemma}[Approximation property]\label{lemma approximation}
Let $2\leq k\leq L$, and let $s(p)$ and $m_{p,k}$ be as in
the introduction. For every $v_k\in V_k$,
\begin{subequations}
\begin{align}
 \norm{\nabla(I-P_{k-1})v_k}_{L^p(\Omega)}
 &\leq Ch_k m_{p',k}\norm{A_kv_k}_{L^p(\Omega)},
 &&1\leq p\leq2, \label{approximation 2.1}\\
 \norm{\nabla(I-P_{k-1})v_k}_{L^p(\Omega)}
 &\leq Ch_k^\sigma\norm{A_k^{(1+\sigma)/2}v_k}_{L^p(\Omega)},
 &&\begin{gathered}
  2\leq p\leq\infty,\\[-2pt]0\leq\sigma\leq s(p).
 \end{gathered}\label{approximation 2.2}
\end{align}
Moreover, for $1\leq p\leq2$ and every $\nu\geq1$,
\begin{equation}\label{eq:shifted-approximation}
 \norm{\nabla(I-P_{k-1})v_k}_{L^p(\Omega)}
 \leq Ch_k(1+\log\nu)^{2/p-1}
 \norm{\bigl((\nu h_k^2)^{-1}I+A_k\bigr)v_k}_{L^p(\Omega)}.
\end{equation}
\end{subequations}
The constant $C$ is independent of $k$, $p$, $\sigma$ and $\nu$.
\end{lemma}

\begin{proof}
Let $1\leq p\leq2$. For $w_k\in V_k$, Galerkin orthogonality
and the definition of $A_k$ give
\begin{align*}
 |a((I-P_{k-1})v_k,w_k)|
 &=|(A_kv_k,(I-P_{k-1})w_k)|\\
 &\leq Ch_km_{p',k}\norm{A_kv_k}_{L^p(\Omega)}
                    \norm{\nabla w_k}_{L^{p'}(\Omega)}.
\end{align*}
In the last step we applied \eqref{approximation 1} on level $k-1$
to $w_k$ with exponent $p'$ and used $h_{k-1}\simeq h_k$. Taking the supremum in
\eqref{eq:dual-coarse-complement} proves \eqref{approximation 2.1}.

At $p=2$ and $\sigma=1$, \eqref{approximation 2.2} follows from
\eqref{approximation 2.1} since $m_{2,k}=1$. For the $L^\infty$ boundary estimate, we use the Ritz error estimate
\begin{equation}\label{W1-sp error}
 \norm{(I-P_h)u}_{(L^1(\Omega),W_0^{1,1}(\Omega))_{1-\alpha_0,1}}
 \leq Ch^{\alpha_0}\norm{\nabla u}_{L^1(\Omega)},
 \qquad u\in W_0^{1,1}(\Omega),
\end{equation}
which is proved in Appendix~\ref{app:ritz-interpolation}. Let $w_k\in V_k$ and let $\xi\in\mathbb C$ satisfy
$2\mathrm{Re}\,\xi=1-\alpha_0$. Applying \eqref{DAhs 3} at $p=1$
to $(I-P_{k-1})w_k\in V_k$ and \eqref{W1-sp error} on
level $k-1$, we obtain
\begin{equation}\label{eq:preceding L1}
 \norm{A_k^\xi(I-P_{k-1})w_k}_{L^1(\Omega)}
 \leq C e^{\pi|\mathrm{Im}\,\xi|}h_k^{\alpha_0}
       \norm{\nabla w_k}_{L^1(\Omega)}.
\end{equation}
Here we used $|\sin(\pi\xi)|\leq e^{\pi|\mathrm{Im}\,\xi|}$
and $h_{k-1}\simeq h_k$.

For $0\leq\mathrm{Re}\,z\leq1$, set $\psi(z)=1-(1-\alpha_0)z$ and
\begin{equation*}
 T_zf=h_k^{-\psi(z)}
      \nabla(I-P_{k-1})A_k^{-(1+\psi(z))/2}Q_kf .
\end{equation*}
The finite spectral sum defines an analytic family on each fixed mesh.

On the line $\mathrm{Re}\,z=0$, we have
$\psi(iy)=1-i(1-\alpha_0)y$, and hence
$|h_k^{-\psi(iy)}|=h_k^{-1}$. Since $m_{2,k}=1$,
\eqref{approximation 2.1} at $p=2$ yields
\begin{align*}
 \norm{T_{iy}f}_{L^2(\Omega)}
 &= h_k^{-1}\norm{\nabla(I-P_{k-1})
      A_k^{-1+i(1-\alpha_0)y/2}Q_kf}_{L^2(\Omega)}\\
 &\leq C\norm{A_k^{i(1-\alpha_0)y/2}Q_kf}_{L^2(\Omega)}\\
 &= C\norm{Q_kf}_{L^2(\Omega)}
 \leq C\norm{f}_{L^2(\Omega)}.
\end{align*}
Here we used the $L^2$ contractivity
of $Q_k$ and the fact $
\|A_k^{it}\tilde{v}_k\|_{L^2(\Omega)}=\|\tilde{v}_k\|_{L^2(\Omega)}
$ for any $\tilde{v}_k\in V_k$. The latter follows from the unitarity of the imaginary powers of
a positive definite self-adjoint operator; see \cite[p.~256]{Sasso2004}.

On $\mathrm{Re}\,z=1$, Galerkin orthogonality and the adjoint
identity $(A_k^\xi)^*=A_k^{\overline{\xi}}$ give
\begin{equation*}
 a((I-P_{k-1})A_k^{-(1+\psi(z))/2}Q_kf,w_k)
 =(f,A_k^{(1-\overline{\psi(z)})/2}(I-P_{k-1})w_k).
\end{equation*}
For $z=1+iy$, $|h_k^{-\psi(z)}|=h_k^{-\alpha_0}$. Take
$\xi=(1-\overline{\psi(z)})/2=(1-\alpha_0)(1-iy)/2$. Applying
\eqref{eq:dual-coarse-complement} with $p=\infty$ to
$(I-P_{k-1})A_k^{-(1+\psi(z))/2}Q_kf$ and using the Galerkin
identity above, we obtain
\begin{align*}
 \norm{T_{1+iy}f}_{L^\infty(\Omega)}
 &\leq Ch_k^{-\alpha_0}
       \sup_{0\ne w_k\in V_k}
       \frac{\bigl|(f,A_k^{\xi} (I-P_{k-1})w_k)\bigr|}
            {\norm{\nabla w_k}_{L^1(\Omega)}} \\
 &\leq Ch_k^{-\alpha_0}\norm{f}_{L^\infty(\Omega)}
       \sup_{0\ne w_k\in V_k}
       \frac{\norm{A_k^{\xi} (I-P_{k-1})w_k}_{L^1(\Omega)}}
            {\norm{\nabla w_k}_{L^1(\Omega)}} \\
 &\leq Ce^{\pi(1-\alpha_0)|y|/2}\norm{f}_{L^\infty(\Omega)}.
\end{align*}
The last inequality follows from \eqref{eq:preceding L1}, since
$|\mathrm{Im}\,\xi|=(1-\alpha_0)|y|/2$.

To obtain bounds uniform in $y$ on both boundary lines, consider
the analytic family $e^{z^2}T_z$. For $z=iy$, the multiplier has
modulus $e^{-y^2}\leq 1$. For $z=1+iy$, its modulus is $e^{1-y^2}$,
so the preceding $L^\infty$ estimate gives
\begin{align*}
 \norm{e^{(1+iy)^2}T_{1+iy}f}_{L^\infty(\Omega)}
 &\leq C e^{1-y^2+\pi(1-\alpha_0)|y|/2}\norm{f}_{L^\infty(\Omega)}\\
 &\leq C\norm{f}_{L^\infty(\Omega)}.
\end{align*}
Thus, each component of $e^{z^2}T_z$ satisfies an $L^2$
operator bound on $x=0$ and an $L^\infty$ operator bound on $x=1$,
with a common constant independent of $k$ and $y$.

For $2<p<\infty$, choose $\theta=1-2/p$, so that
$1/p=(1-\theta)/2$. Applying Stein's interpolation theorem
\cite{Stein1956} in the form stated in
\cite[Theorem~1.3.7]{Grafakos2014} to each component of
$e^{z^2}T_z$, we obtain
\begin{equation*}
 e^{\theta^2}\norm{(T_\theta f)_j}_{L^p(\Omega)}
 \leq C\norm{f}_{L^p(\Omega)}, \qquad j=1,\ldots,d.
\end{equation*}
Summing over the components yields
\begin{equation*}
 \norm{T_\theta f}_{L^p(\Omega)}
 \leq C\norm{f}_{L^p(\Omega)}, \qquad f\in L^p(\Omega),
\end{equation*}
with $C$ independent of $p$ and $k$. For $p=2$ and $p=\infty$,
the same estimate follows by taking $y=0$ in the respective
boundary bounds, with $\theta=0$ and $\theta=1$.
Since $\psi(\theta)=\alpha_0+2(1-\alpha_0)/p=s(p)$, we now take
$f=A_k^{(1+s(p))/2}v_k\in V_k$. Then $Q_kf=f$, and the definition
of $T_\theta$ gives
$T_\theta f=h_k^{-s(p)}\nabla(I-P_{k-1})v_k$.
Substitution into the preceding estimate proves
\eqref{approximation 2.2} for $\sigma=s(p)$.

For $0\leq\sigma<s(p)$, set $\varepsilon=(s(p)-\sigma)/2$, and hence
$0<\varepsilon\leq1/2$. As in the proof of Lemma~\ref{lemma smoothing}, we write
$A_k(tI+A_k)^{-1}$ as $I-t(tI+A_k)^{-1}$ and as
$(tI+A_k)^{-1}A_k$. Applying \eqref{discrete res Linfty} with
$\lambda=-t$ to these two expressions gives, for $z_k\in V_k$ and
$t>0$,
\begin{align*}
 \norm{A_k(tI+A_k)^{-1}z_k}_{L^p(\Omega)}
 &\leq C\min\bigl\{\norm{z_k}_{L^p(\Omega)},
                   t^{-1}\norm{A_kz_k}_{L^p(\Omega)}\bigr\}\\
 &\leq C\min\{1,h_k^{-2}/t\}\norm{z_k}_{L^p(\Omega)},
\end{align*}
where the second inequality uses the inverse estimate for $A_k$
from the proof of Lemma~\ref{lemma:discrete resolvent estimate}.
Splitting the integral in the Balakrishnan formula
\eqref{eq:fractional-power-integral} at $t=h_k^{-2}$, we obtain
\begin{equation*}
 \norm{A_k^\varepsilon z_k}_{L^p(\Omega)}
 \leq C\frac{\sin(\pi\varepsilon)}
              {\pi\varepsilon(1-\varepsilon)}
       h_k^{-2\varepsilon}\norm{z_k}_{L^p(\Omega)}
 \leq Ch_k^{-2\varepsilon}\norm{z_k}_{L^p(\Omega)}.
\end{equation*}
Since $(1+s(p))/2=\varepsilon+(1+\sigma)/2$, \eqref{approximation 2.2} at $\sigma=s(p)$
gives
\begin{align*}
 \norm{\nabla(I-P_{k-1})v_k}_{L^p(\Omega)}
 &\leq Ch_k^{s(p)}
       \norm{A_k^\varepsilon A_k^{(1+\sigma)/2}v_k}_{L^p(\Omega)}\\
 &\leq Ch_k^{s(p)-2\varepsilon}
       \norm{A_k^{(1+\sigma)/2}v_k}_{L^p(\Omega)},
\end{align*}
which proves \eqref{approximation 2.2} since $s(p)-2\varepsilon=\sigma$.

To prove \eqref{eq:shifted-approximation}, we first consider $p=1$.
We use the identity
\begin{equation*}
 \bigl((\nu h_k^2)^{-1}I+A_k\bigr)^{-1}
 =\int_{(\nu h_k^2)^{-1}}^\infty \mathcal R_k(-t)^2\,\mathrm dt,
\end{equation*}
which follows by differentiating $(tI+A_k)^{-1}$ with respect to $t$.
We estimate the integrand in two ways.

For $t>0$ and $f_k\in V_k$, let
$u=\mathcal R(-t)\mathcal R_k(-t)f_k$. Since
$\mathcal R_k(-t)f_k\in W_0^{1,1}(\Omega)$, estimates
\eqref{con 2,p to 1,p} and \eqref{discrete res W1infty} give
\begin{equation*}
 \norm{D^2u}_{L^1(\Omega)}
 \leq Ct^{-1/2}\norm{\nabla\mathcal R_k(-t)f_k}_{L^1(\Omega)}
 \leq Ct^{-1}\norm{f_k}_{L^1(\Omega)}.
\end{equation*}
The variational equations give
$\mathcal R_k(-t)^2 f_k=P_{h_k,-t}u$. Since
$\Pi_{h_{k-1}}^r u\in V_{k-1}\subset V_k$, we have
\begin{equation*}
 (I-P_{k-1})\mathcal R_k(-t)^2 f_k
 =(I-P_{k-1})P_{h_k,-t}(u-\Pi_{h_{k-1}}^r u).
\end{equation*}
Thus \eqref{nabla Lp stability of Rh},
\eqref{eq:W1p stability of parameter-dependent Ritz projection}
and the Scott--Zhang estimate \cite[(4.3)]{ScottZhang90} yield
\begin{equation*}
 \norm{\nabla(I-P_{k-1})\mathcal R_k(-t)^2 f_k}_{L^1(\Omega)}
 \leq Ch_k\norm{D^2u}_{L^1(\Omega)}
 \leq Ch_kt^{-1}\norm{f_k}_{L^1(\Omega)}.
\end{equation*}
On the other hand, by \eqref{nabla Lp stability of Rh}, the inverse
inequality and \eqref{discrete res Linfty}, the same left-hand side
is bounded by $Ch_k^{-1}t^{-2}\norm{f_k}_{L^1(\Omega)}$.
Splitting the integral at $t=h_k^{-2}$, we obtain
\begin{align*}
 &\norm{\nabla(I-P_{k-1})\bigl((\nu h_k^2)^{-1}I+A_k\bigr)^{-1}
           f_k}_{L^1(\Omega)}\\
 &\quad\leq C\left(h_k\int_{(\nu h_k^2)^{-1}}^{h_k^{-2}}
                \frac{\mathrm dt}{t}
        +h_k^{-1}\int_{h_k^{-2}}^\infty\frac{\mathrm dt}{t^2}\right)
        \norm{f_k}_{L^1(\Omega)}
 =Ch_k(1+\log\nu)\norm{f_k}_{L^1(\Omega)}.
\end{align*}

At $p=2$, \eqref{approximation 2.1} and the spectral theorem give
the corresponding bound $Ch_k\norm{f_k}_{L^2(\Omega)}$, since
$\norm{A_k((\nu h_k^2)^{-1}I+A_k)^{-1}}_{L^2\to L^2}\leq1$
on $V_k$. By \eqref{Lp stability of Qh}, we may apply the
Riesz--Thorin theorem to each component of
\[
 \nabla(I-P_{k-1})\bigl((\nu h_k^2)^{-1}I+A_k\bigr)^{-1}Q_k
\]
between $L^1(\Omega)$ and $L^2(\Omega)$. The weight of the $L^1$
bound is $2/p-1$. Taking $f_k=((\nu h_k^2)^{-1}I+A_k)v_k$ and
using $Q_k f_k=f_k$ proves \eqref{eq:shifted-approximation}.
\end{proof}

\begin{remark}[Sharpness for linear elements]
\label{rem:sharp-coarse-gradient}
For piecewise linear elements, the factor $1+|\log h_k|$ in
\eqref{approximation 2.1} at $p=1$ is sharp. To see this, consider the
dyadic triangulations of the unit square used by
Reusken~\cite[Section~7]{MR1276706}, and let $V_{k-1}\subset V_k$
be the piecewise linear finite element spaces on two consecutive
levels.
Let $g_k\in V_k$ be the discrete Green's function at
$x_*=(1/2,1/2)$, defined by
\begin{equation*}
 a(z_k,g_k)=z_k(x_*), \qquad z_k\in V_k.
\end{equation*}
Define $g_{k-1}$ analogously on the coarse grid. For every
$\phi\in L^\infty(\Omega)$, \eqref{Lp stability of Qh} gives
$|(A_kg_k,\phi)|=|(Q_k\phi)(x_*)|\leq C\norm{\phi}_{L^\infty(\Omega)}$,
so $\norm{A_kg_k}_{L^1(\Omega)}\leq C$ uniformly in $k$.

The construction in \cite[Fig.~2 and Lemmas~7.2--7.4]{MR1276706}
gives a function $w_k\in V_k$ satisfying
\begin{equation*}
 \norm{w_k}_{L^\infty(\Omega)}=\tfrac14,\qquad
 w_k(x_*)=0,\qquad P_{k-1}w_k=g_{k-1},\qquad
 g_{k-1}(x_*)\geq c|\log h_k|
\end{equation*}
for all sufficiently small $h_k$. Indeed, the nodal construction
gives $a(z_{k-1},w_k)=z_{k-1}(x_*)$ for every $z_{k-1}\in V_{k-1}$,
which identifies the coarse Ritz projection. Testing the defining
equation for $g_k$ with $(I-P_{k-1})w_k$ and using Galerkin
orthogonality, we obtain
\begin{align*}
 c|\log h_k|
 &\leq |((I-P_{k-1})w_k)(x_*)|
  = |a(w_k,(I-P_{k-1})g_k)|\\
 &\leq \norm{\nabla w_k}_{L^\infty(\Omega)}
       \norm{\nabla(I-P_{k-1})g_k}_{L^1(\Omega)}
 \leq Ch_k^{-1}\norm{\nabla(I-P_{k-1})g_k}_{L^1(\Omega)},
\end{align*}
where the last step uses the inverse inequality and
$\norm{w_k}_{L^\infty(\Omega)}\leq1$. 
Since $\norm{A_kg_k}_{L^1(\Omega)}\leq C$, this lower bound
matches the upper bound in \eqref{approximation 2.1} at $p=1$.

The same example shows that the factor $1+\log\nu$ in
\eqref{eq:shifted-approximation} at $p=1$ cannot be replaced by
$o(\log\nu)$ uniformly in $k$. Indeed, take $\nu=h_k^{-2}$ and
$v_k=g_k$. By \eqref{discrete res Linfty} at $\lambda=0$,
$\norm{g_k}_{L^1(\Omega)}\leq C\norm{A_kg_k}_{L^1(\Omega)}$.
Thus $\norm{(I+A_k)g_k}_{L^1(\Omega)}\leq C$, while the preceding
lower bound is $ch_k|\log h_k|=(c/2)h_k\log\nu$.
This argument concerns the approximation estimate for arbitrary
$v_k\in V_k$ and does not establish sharpness for smoothed errors.
\end{remark}

\subsection{Convergence estimates}\label{subsec:convergence}

We first estimate the gradient of the error after coarse-grid
correction in terms of the $L^p$ norm of the initial error.
This estimate will be used both for the $L^p$ bound and, together
with \eqref{eq:other-change-gradient}, for the $W^{1,p}$ bound.

\begin{lemma}\label{lem:smoothed-coarse-gradient}
Let $2\leq k\leq L$, $v_k\in V_k$, and let $\nu\geq1$ be an integer.
Under Assumption~\ref{ass:smoothing}, we have
\begin{equation}\label{eq:other-value-to-coarse-gradient}
 \norm{\nabla(I-P_{k-1})S_k^\nu v_k}_{L^p(\Omega)}
 \leq Ch_k^{-1}\mu_{p,k}(\nu)\nu^{-(1+s(p))/2}\norm{v_k}_{L^p(\Omega)}
\end{equation}
for every $1\leq p\leq\infty$.
The constant $C$ is independent of $k$, $\nu$ and $p$.
\end{lemma}

\begin{proof}
For $2\leq p\leq\infty$, we apply \eqref{approximation 2.2} with
$\sigma=s(p)$ and then \eqref{smoothing} to obtain
\begin{align*}
 \norm{\nabla(I-P_{k-1})S_k^\nu v_k}_{L^p(\Omega)}
 &\leq Ch_k^{s(p)}
       \norm{A_k^{(1+s(p))/2}S_k^\nu v_k}_{L^p(\Omega)}\\
 &\leq Ch_k^{s(p)}(\nu h_k^2)^{-(1+s(p))/2}\norm{v_k}_{L^p(\Omega)}\\
 &=Ch_k^{-1}\nu^{-(1+s(p))/2}\norm{v_k}_{L^p(\Omega)}.
\end{align*}
For $1\leq p<2$, \eqref{approximation 2.1} and \eqref{smoothing}
with $\gamma=1$ give
\begin{align*}
 \norm{\nabla(I-P_{k-1})S_k^\nu v_k}_{L^p(\Omega)}
 &\leq Ch_km_{p',k}\norm{A_kS_k^\nu v_k}_{L^p(\Omega)}\\
 &\leq C m_{p',k}(\nu h_k)^{-1}\norm{v_k}_{L^p(\Omega)}.
\end{align*}
Alternatively, applying \eqref{eq:shifted-approximation} to
$S_k^\nu v_k$ and using \eqref{smoothing} with $\gamma=1,0$, we have
\begin{align*}
 &\norm{\nabla(I-P_{k-1})S_k^\nu v_k}_{L^p(\Omega)}\\
 &\quad\leq Ch_k(1+\log\nu)^{2/p-1}
       \left(\norm{A_kS_k^\nu v_k}_{L^p(\Omega)}
       +\frac{\norm{S_k^\nu v_k}_{L^p(\Omega)}}{\nu h_k^2}\right)\\
 &\quad\leq C(1+\log\nu)^{2/p-1}(\nu h_k)^{-1}\norm{v_k}_{L^p(\Omega)}.
\end{align*}
Taking the smaller of these two bounds and recalling that $s(p)=1$
for $1\leq p<2$ proves \eqref{eq:other-value-to-coarse-gradient}.
\end{proof}

We now combine Lemma~\ref{lem:smoothed-coarse-gradient} with the
Ritz error estimate \eqref{approximation 1} and the smoothing
estimates of Lemma~\ref{lemma smoothing}.

\begin{theorem}[Convergence of the two-grid algorithm]
\label{theorem Convergence of the two-grid algorithm}
Let $2\leq k\leq L$, $e_0\in V_k$, and let $\nu_k\geq1$ be an integer.
Under Assumption~\ref{ass:smoothing}, for $2\leq p\leq\infty$ we have
\begin{equation}\label{two grid Lp}
 \norm{(I-P_{k-1})S_k^{\nu_k}e_0}_{L^p(\Omega)}
 \leq C m_{p,k}\nu_k^{-(1+s(p))/2}\norm{e_0}_{L^p(\Omega)}.
\end{equation}
Moreover, for $1\leq p\leq\infty$,
\begin{equation}\label{two grid W1p}
 \norm{\nabla(I-P_{k-1})S_k^{\nu_k}e_0}_{L^p(\Omega)}
 \leq C\mu_{p,k}(\nu_k)\nu_k^{-s(p)/2}\norm{\nabla e_0}_{L^p(\Omega)}.
\end{equation}
The constant $C$ is independent of $k$, $h_k$, $\nu_k$ and $p$.
\end{theorem}

\begin{proof}
Let $w_k=S_k^{\nu_k}e_0$ be the error after $\nu_k$ pre-smoothing
steps. For $2\leq p\leq\infty$, we apply \eqref{approximation 1}
on level $k-1$ to $(I-P_{k-1})w_k$. Since
$(I-P_{k-1})^2=I-P_{k-1}$, it follows from
\eqref{eq:other-value-to-coarse-gradient} that
\begin{align*}
 \norm{(I-P_{k-1})w_k}_{L^p(\Omega)}
 &\leq Ch_{k-1}m_{p,k-1}
       \norm{\nabla(I-P_{k-1})w_k}_{L^p(\Omega)}\\
 &\leq C m_{p,k}\nu_k^{-(1+s(p))/2}\norm{e_0}_{L^p(\Omega)},
\end{align*}
where we used $h_{k-1}\simeq h_k$ and $m_{p,k-1}\simeq m_{p,k}$.
This proves \eqref{two grid Lp}.

To prove \eqref{two grid W1p}, we use \eqref{eq:smoothing-difference}
as in the proof of Lemma~\ref{lemma smoothing}. For every integer
$m\geq1$, applying \eqref{eq:other-value-to-coarse-gradient} to
$(I-S_k^m)e_0$ and then using \eqref{eq:other-change-gradient}, we obtain
\begin{align*}
 &\norm{\nabla(I-P_{k-1})(S_k^m-S_k^{2m})e_0}_{L^p(\Omega)}\\
 &\qquad\leq Ch_k^{-1}\mu_{p,k}(m)m^{-(1+s(p))/2}
                   \norm{(I-S_k^m)e_0}_{L^p(\Omega)}\\
 &\qquad\leq C\mu_{p,k}(m)m^{-s(p)/2}\norm{\nabla e_0}_{L^p(\Omega)}.
\end{align*}
By \eqref{eq:other-value-to-coarse-gradient},
$\nabla(I-P_{k-1})S_k^m e_0$ tends to zero in $L^p(\Omega)$ as
$m\to\infty$ on each fixed level. Moreover, the definition of
$\mu_{p,k}$ gives
$\mu_{p,k}(2^j\nu_k)\leq (1+j\log2)\mu_{p,k}(\nu_k)$
for $j\geq0$. Taking $m=2^j\nu_k$ and summing the differences yields
\begin{align*}
 &\norm{\nabla(I-P_{k-1})S_k^{\nu_k}e_0}_{L^p(\Omega)}\\
 &\quad\leq C\mu_{p,k}(\nu_k)\nu_k^{-s(p)/2}
       \sum_{j=0}^\infty (1+j\log2)2^{-js(p)/2}
       \norm{\nabla e_0}_{L^p(\Omega)}.
\end{align*}
The series is uniformly bounded in $p$ since $s(p)\geq\alpha_0>0$.
\end{proof}

\begin{remark}[Two-grid reduction in the $L^p$ norm]
\label{rem:two-grid-fixed-steps}
For $1\leq p<2$, the factor in \eqref{two grid W1p} is bounded by
$C(1+\log\nu_k)\nu_k^{-1/2}$. For $2\leq p\leq\infty$, it is
bounded by $C\nu_k^{-\alpha_0/2}$. Hence a sufficiently large number
of pre-smoothing steps, independent of $k$ and $p$, gives a two-grid
contraction in every $W^{1,p}$ seminorm. For $r\geq2$, the same
holds in $L^p$ for $2\leq p\leq\infty$ by \eqref{two grid Lp}.
For linear elements, $m_{p,k}\simeq\min\{p,1+|\log h_k|\}$
uniformly in $p$ and $k$, so a mesh-independent choice still
suffices for each fixed $2\leq p<\infty$.

For linear elements and a fixed number $\nu$ of pre-smoothing steps,
the single logarithm in the $L^\infty$ estimate is sharp.
It improves the squared logarithm in Reusken's upper bound for
damped Jacobi and damped Gauss--Seidel smoothing
\cite[Theorem~6.1]{MR1276706}. To see the necessity of the logarithm, take the function $w_k$ on the unit square
from Remark~\ref{rem:sharp-coarse-gradient}. For each of the three
smoothers, the choice of $\omega$ in the proof of
Lemma~\ref{lem:other-powers} gives
$\norm{I-S_k}_{\ell^p\to\ell^p}\leq1/2$
in nodal coordinates. The Neumann series and nodal norm equivalence
therefore yield $\norm{S_k^{-1}}_{L^p\to L^p}\leq M$ with $M>1$
independent of $k$ and $p$. Following Reusken~\cite[Theorem~7.6]{MR1276706}, we test
the two-grid operator with $S_k^{-\nu}w_k$.
The inverse inequality on a triangle containing $x_*$
then yields
\[
 \frac{\norm{(I-P_{k-1})w_k}_{L^p(\Omega)}}
      {\norm{S_k^{-\nu}w_k}_{L^p(\Omega)}}
 \geq cM^{-\nu}h_k^{2/p}|\log h_k|,
 \qquad 2\leq p\leq\infty.
\]
At $p=\infty$, this yields the lower bound $cM^{-\nu}|\log h_k|$.
In particular, a prescribed contraction factor $\Lambda<1$ requires
$\nu\geq\log(c|\log h_k|/\Lambda)/\log M$ on sufficiently fine
meshes. For large finite $p$, choosing a dyadic level with
$|\log h_k|\simeq p$ also gives a lower bound of order $M^{-\nu}p$.
\end{remark}

We now pass from the two-grid estimates to the $W$-cycle.
The argument uses only the stability of $S_j^{\nu_j}$ and the
two-grid bound in the norm under consideration.
We therefore prove Theorem~\ref{theorem main multigrid} for any stationary linear smoother satisfying 
Assumption 4.1, including the three smoothers in Lemma~\ref{lem:other-powers}.

\begin{proof}[Proof of Theorem~\ref{theorem main multigrid}.]
We use the coarse-grid error decomposition from the proof of
\cite[Theorem~6.5.9]{MR2373954}. Identify $V_{j-1}$ with its image
in $V_j$ and denote the error-propagation operator of one $W$-cycle
by $E_j$. The exact solve on the coarsest level gives $E_1=0$.

On level $j\geq2$, let $e_0=A_j^{-1}f-z_0$ and
$u=S_j^{\nu_j}e_0$. The restricted residual satisfies
$(f_{j-1},w)=a(u,w)$ for every $w\in V_{j-1}$. Hence the exact
coarse correction is $\tilde b=P_{j-1}u$. Starting with $b^{(0)}=0$,
the two recursive calls give $\tilde b-b^{(2)}=E_{j-1}^2\tilde b$.
Subtracting $b^{(2)}$ from $u$ yields
\begin{equation}\label{eq:w-cycle-operator}
 E_j=(I-P_{j-1})S_j^{\nu_j}+E_{j-1}^2P_{j-1}S_j^{\nu_j}.
\end{equation}

Fix either $\norm{\cdot}_{L^p(\Omega)}$ or
$\seminorm{\cdot}_{W^{1,p}(\Omega)}$ in the range of the theorem.
Let $d_j$ and $b_j$ denote the induced operator norms of $E_j$
and $(I-P_{j-1})S_j^{\nu_j}$, respectively. By \eqref{smoothing}
with $\gamma=0$ and \eqref{eq:smoothing-W1p}, the induced norm of $S_j^{\nu_j}$ is bounded by a constant
$C_S\geq1$ independent of $j$, $\nu_j$, and $p$. The inclusion of $V_{j-1}$ in $V_j$ preserves the chosen norm. Since
$P_{j-1}S_j^{\nu_j}=S_j^{\nu_j}-(I-P_{j-1})S_j^{\nu_j}$, we obtain
\begin{equation}\label{eq:w-cycle-recursion}
 d_1=0,\qquad d_j\leq b_j+(C_S+b_j)d_{j-1}^2 .
\end{equation}

For $2\leq k\leq L$, put $b_*=\max_{2\leq j\leq k}b_j$.
If $4b_*(C_S+b_*)\leq1$, the smaller root of $x=b_*+(C_S+b_*)x^2$ is
$x=2b_*/(1+\sqrt{1-4b_*(C_S+b_*)})$. Starting with $d_1=0$,
induction in \eqref{eq:w-cycle-recursion} gives
\begin{equation}\label{eq:w-cycle-factor}
 \max_{1\leq j\leq k} d_j
 \leq \frac{2b_*}{1+\sqrt{1-4b_*(C_S+b_*)}}\leq 2b_* .
\end{equation}
In particular, $b_*\leq\Lambda/[4(C_S+1)]$ implies $d_k\leq\Lambda$
for every $0<\Lambda<1$.

It remains to show that the step conditions imply
$b_j\leq\Lambda/[4(C_S+1)]$ on every level $j\geq2$.
Let $C_0$ be a common constant in \eqref{two grid Lp} and
\eqref{two grid W1p}. For $2\leq p\leq\infty$, the respective
conditions give $b_j\leq C_0\Lambda/C$ since $\mu_{p,j}=1$ in
this range.

For the $W^{1,p}$ seminorm with $1\leq p<2$, we have $s(p)=1$.
The function $t\mapsto t^{-1/2}\mu_{p,j}(t)$ is nonincreasing for
$t\geq e$, since $0<2/p-1\leq1$. For $C\geq2$, set
\[
 t_j=\left(C\mu_{p,j}(\Lambda^{-1})/\Lambda\right)^2.
\]
Then $t_j\geq e$ and $\nu_j\geq t_j$ by
\eqref{main theorem W1p conditions}. Since
$\mu_{p,j}(\Lambda^{-1})\leq1+\log(\Lambda^{-1})$, we obtain
\[
 1+\log t_j\leq(4+2\log C)(1+\log(\Lambda^{-1})).
\]
Raising both sides to the power $2/p-1$ and taking the minimum
with $m_{p',j}$ gives
$\mu_{p,j}(t_j)\leq(4+2\log C)\mu_{p,j}(\Lambda^{-1})$.
Consequently, \eqref{two grid W1p} yields
\[
 b_j\leq C_0 t_j^{-1/2}\mu_{p,j}(t_j)
 \leq C_0\frac{4+2\log C}{C}\Lambda .
\]
Choosing $C$ sufficiently large in terms of $C_0$ and $C_S$ now
proves both assertions.
\end{proof}

\begin{remark}[Sharpness of the logarithmic factor for the $W$-cycle]
\label{rem:w-cycle-lower}
For linear elements, the single logarithmic factor in the
maximum-norm estimate for the two-grid method is also sharp
for the full multigrid $W$-cycle. We first establish the upper
bound under Assumption~\ref{ass:smoothing}. Suppose that the
same number $\nu$ of pre-smoothing steps is used on each level
except the coarsest. We show that, for sufficiently large $\nu$,
\begin{equation}\label{eq:W-upper-bound}
 \norm{E_k}_{L^\infty(\Omega)\to L^\infty(\Omega)}
 \leq C(1+|\log h_k|),
\end{equation}
where $C$ is independent of $k$, $h_k$ and $\nu$.

To prove \eqref{eq:W-upper-bound}, we exploit the
$W^{1,\infty}$ contraction of one of the two recursive calls
in \eqref{eq:w-cycle-operator}. By \eqref{two grid W1p} and
\eqref{eq:w-cycle-factor}, for sufficiently large $\nu$,
\begin{equation*}
 \norm{\nabla E_jv_j}_{L^\infty(\Omega)}
 \leq C\nu^{-\alpha_0/2}
       \norm{\nabla v_j}_{L^\infty(\Omega)},
 \qquad v_j\in V_j,\quad 2\leq j\leq L.
\end{equation*}
For $1\leq j\leq L$, let $B_j$ be the smallest nonnegative
constant such that
\begin{equation*}
 \norm{E_jv_j}_{L^\infty(\Omega)}
 \leq B_jh_j\ell_{1,h_j}
       \norm{\nabla v_j}_{L^\infty(\Omega)},
 \qquad v_j\in V_j.
\end{equation*}
Clearly, $B_1=0$. For the first term in
\eqref{eq:w-cycle-operator}, \eqref{approximation 1} and
\eqref{eq:smoothing-W1p} give
\begin{equation*}
 \norm{(I-P_{j-1})S_j^\nu v_j}_{L^\infty(\Omega)}
 \leq Ch_{j-1}\ell_{1,h_{j-1}}
       \norm{\nabla v_j}_{L^\infty(\Omega)}.
\end{equation*}
For the second term, applying the definition of $B_{j-1}$
to the outer occurrence of $E_{j-1}$ and the preceding
gradient contraction estimate to the inner one, we obtain
\begin{align*}
 &\norm{E_{j-1}^2P_{j-1}S_j^\nu v_j}_{L^\infty(\Omega)}\\
 &\quad\leq B_{j-1}h_{j-1}\ell_{1,h_{j-1}}
       \norm{\nabla E_{j-1}P_{j-1}S_j^\nu v_j}_{L^\infty(\Omega)}\\
 &\quad\leq CB_{j-1}h_{j-1}\ell_{1,h_{j-1}}\nu^{-\alpha_0/2}
       \norm{\nabla P_{j-1}S_j^\nu v_j}_{L^\infty(\Omega)}\\
 &\quad\leq CB_{j-1}h_{j-1}\ell_{1,h_{j-1}}\nu^{-\alpha_0/2}
       \norm{\nabla v_j}_{L^\infty(\Omega)},
\end{align*}
where the last inequality follows from
\eqref{nabla Lp stability of Rh} and \eqref{eq:smoothing-W1p}.
Since $h_{j-1}\simeq h_j$ and
$\ell_{1,h_{j-1}}\simeq\ell_{1,h_j}$, combining the two
estimates yields
\begin{equation*}
 B_j\leq C_1+C_2\nu^{-\alpha_0/2}B_{j-1}.
\end{equation*}
Taking $\nu$ sufficiently large so that
$C_2\nu^{-\alpha_0/2}\leq1/2$, we obtain $B_j\leq2C_1$
by induction. The inverse inequality now gives
\begin{equation*}
 \norm{E_kv_k}_{L^\infty(\Omega)}
 \leq Ch_k\ell_{1,h_k}\norm{\nabla v_k}_{L^\infty(\Omega)}
 \leq C\ell_{1,h_k}\norm{v_k}_{L^\infty(\Omega)},
\end{equation*}
which proves \eqref{eq:W-upper-bound}.

We next show that the logarithmic factor in
\eqref{eq:W-upper-bound} is sharp. The two-grid lower bound
in Remark~\ref{rem:two-grid-fixed-steps} does not immediately
carry over to the $W$-cycle, since the additional term
$E_{k-1}^2P_{k-1}S_k^\nu$ in \eqref{eq:w-cycle-operator}
may partially cancel the two-grid error. We control this
term by the contraction of the $W$-cycle in the energy norm.

Consider the triangulations of the unit square in
Remark~\ref{rem:sharp-coarse-gradient} and assume in addition
that
\begin{equation*}
 \norm{S_j^{-1}}_{L^\infty(\Omega)\to L^\infty(\Omega)}
 \leq M,\qquad 2\leq j\leq L,
\end{equation*}
with $M>1$ independent of $j$. This condition holds for
each of the three smoothers in Lemma~\ref{lem:other-powers},
as shown in Remark~\ref{rem:two-grid-fixed-steps}.
Moreover, by \eqref{main theorem W1p} at $p=2$, for
sufficiently large fixed $\nu$, there exists $0<q<1$
independent of $j$ such that
\begin{equation*}
 \seminorm{E_jv_j}_{H^1(\Omega)}\leq q\seminorm{v_j}_{H^1(\Omega)},
 \qquad v_j\in V_j,\quad 2\leq j\leq L.
\end{equation*}

As in Remark~\ref{rem:two-grid-fixed-steps}, take
$v_k=S_k^{-\nu}w_k$ with $w_k$ from
Remark~\ref{rem:sharp-coarse-gradient}.
Since $P_{k-1}w_k=g_{k-1}$,
\eqref{eq:w-cycle-operator} gives
\begin{equation*}
 E_kv_k=w_k-g_{k-1}+E_{k-1}^2g_{k-1}.
\end{equation*}
By the defining property of the discrete Green's function
$g_{k-1}$ and the energy-norm contraction,
\begin{align*}
 |(E_{k-1}^2g_{k-1})(x_*)|
 &=|a(E_{k-1}^2g_{k-1},g_{k-1})|\\
 &\leq q^2\seminorm{g_{k-1}}_{H^1(\Omega)}^2
 =q^2g_{k-1}(x_*).
\end{align*}
Since $w_k(x_*)=0$, it follows that
\begin{equation*}
 |(E_kv_k)(x_*)|
 \geq (1-q^2)g_{k-1}(x_*).
\end{equation*}
Recalling that $\norm{v_k}_{L^\infty(\Omega)}\leq M^\nu/4$
and $g_{k-1}(x_*)\geq c|\log h_k|$, we obtain
\begin{equation}\label{eq:W-lower-bound}
 \norm{E_k}_{L^\infty(\Omega)\to L^\infty(\Omega)}
 \geq c(1-q^2)M^{-\nu}|\log h_k|
\end{equation}
for all sufficiently small $h_k$.
Together with \eqref{eq:W-upper-bound}, this shows that,
on this family of triangulations, for any fixed and
sufficiently large $\nu$,
\begin{equation*}
 \norm{E_k}_{L^\infty(\Omega)\to L^\infty(\Omega)}
 \simeq 1+|\log h_k|,
\end{equation*}
where the equivalence constants may depend on $\nu$.
\end{remark}

\section{Numerical experiments}
\label{section 5}

Throughout this section, we consider the Poisson problem on the unit
square $\Omega=(0,1)^2$ with homogeneous Dirichlet boundary conditions.
We use two families of nested triangulations of the unit square.
For the first family, we initially partition $\Omega$ into
$4\times4$ congruent squares and bisect each square along its
southwest--northeast diagonal, giving $h_1=\sqrt{2}/4$.
For the second family, we initially partition $\Omega$ into
$2\times2$ congruent squares and connect the center of each
square to its four vertices, giving $h_1=1/2$.
In both families, each refinement divides every square into
four congruent subsquares, which are triangulated in the same
manner as on the initial grid. Thus, the maximum element diameter
on level $k$ satisfies $h_k=2^{1-k}h_1$, $1\leq k\leq L$,
where $L$ denotes the finest level.
Let $V_k$ denote the corresponding Lagrange finite element space
of degree $r$ with zero boundary values.

We consider the three pre-smoothers analyzed in
Appendix~\ref{app:other-smoothers}, namely Richardson iteration,
damped Jacobi and damped forward Gauss--Seidel (GS).
Let $\mathbf M_k$ and $\mathbf K_k$ denote the consistent mass
and stiffness matrices in the standard nodal basis of $V_k$,
respectively. For all three smoothers, the nodal matrix
of the one-step error-propagation operator $S_k$ takes the form
\[
 \mathbf S_k=I-\omega\mathbf W_k^{-1}\mathbf K_k.
\]
For Richardson iteration, we take $\mathbf W_k=h_k^{-2}\mathbf M_k$
and $\omega=1/96$, corresponding to the step size $\tau_k=h_k^2/96$.
For damped Jacobi and GS, we set $\omega=0.2$ and take
$\mathbf W_k$ to be the diagonal and lower triangular parts of
$\mathbf K_k$, respectively, with the latter including the diagonal.
For GS, the interior nodes are ordered by increasing $y$ and then
by increasing $x$ within each row, and damping is applied after
each complete forward sweep.

In all experiments, the coarsest problem is solved exactly.
On each finer level, we employ the same number $\nu$ of
pre-smoothing steps, two recursive coarse-grid calls and no
post-smoothing. We denote by $\mathbf E_k$ the nodal matrix of
the error-propagation operator $E_k$ of one complete $W$-cycle.

In Subsection~\ref{subsec:mg-algebraic-error}, we first examine
the convergence of the $W$-cycle under mesh refinement for a
fixed number $\nu$ of pre-smoothing steps. We then fix the mesh
hierarchy and investigate how increasing $\nu$ affects the
convergence rate in various $L^p$ norms and $W^{1,p}$ seminorms.
In Subsection~\ref{subsec:mg-maximum-norm}, we illustrate
the logarithmic growth of the maximum norm of the $W$-cycle
error-propagation operator established in
Remark~\ref{rem:w-cycle-lower} for linear elements and
compare its mesh dependence with that for quadratic elements.

\subsection{Reduction of the algebraic error}
\label{subsec:mg-algebraic-error}

In this subsection, we use continuous piecewise linear elements
($r=1$) on the first family of triangulations, for which
$h_k=\sqrt{2}/2^{k+1}$. We consider the model problem with
exact solution $u(x,y)=\sin(\pi x)\sin(\pi y)$ and right-hand
side $f=2\pi^2u$.

To measure the algebraic error, we evaluate the load vector
analytically and compute the Galerkin solution $u_L\in V_L$
by a two-dimensional discrete sine transform. For Richardson
iteration, each application of $\mathbf M_k^{-1}$ is approximated
by $34$ Chebyshev iterations starting from zero, using the
spectral interval $[3,12]$ for the scaled mass matrix
$12(2^{k+1})^2\mathbf M_k$.

Starting from $u^{(0)}=0$, we denote by $u^{(i)}$ the
approximation obtained after $i$ complete $W$-cycles.
The corresponding algebraic error $e^{(i)}=u_L-u^{(i)}$
satisfies
\[
 e^{(i)}=E_L e^{(i-1)},\qquad i\geq1.
\]
For all three smoothers, we terminate the iteration when the
relative algebraic error in the $L^\infty$ norm falls below
$10^{-8}$. More precisely, let $N_{\rm stop}$ be the smallest
positive integer $i$ such that
\[
 \frac{\norm{e^{(i)}}_{L^\infty(\Omega)}}
      {\norm{e^{(0)}}_{L^\infty(\Omega)}}<10^{-8}.
\]
To assess the convergence behavior in different norms and
seminorms, we define the average reduction factor per $W$-cycle by
\begin{equation}\label{eq:rhoavg}
 \bar\rho_X=
 \left(\frac{\norm{e^{(N_{\rm stop})}}_X}
            {\norm{e^{(0)}}_X}\right)^{1/N_{\rm stop}},
 \qquad X=L^p,\ W^{1,p}.
\end{equation}
Here, for $X=L^p$ and $X=W^{1,p}$, the notation $\norm{v}_X$
stands for $\norm{v}_{L^p(\Omega)}$ and
$\seminorm{v}_{W^{1,p}(\Omega)}$, respectively. The $L^2$ norm is evaluated using the consistent mass matrix, the $L^\infty$ norm by the
maximum absolute nodal value, and the $W^{1,p}$ seminorms
from the Euclidean lengths of the elementwise constant gradients.

We first fix $\nu=5$ and examine the convergence behavior
under mesh refinement. Table~\ref{tab:smooth-levels} reports
the number of $W$-cycles $N_{\rm stop}$ and the average reduction
factors in the $L^\infty$ norm and the $W^{1,1}$ and
$W^{1,\infty}$ seminorms for $L=2,\ldots,8$.

\begin{table}[!htb]
\centering
\caption{Number of $W$-cycles $N_{\rm stop}$ and average reduction
factors $\bar\rho_X$ for $\nu=5$ pre-smoothing steps per level.}
\label{tab:smooth-levels}
\small
\setlength{\tabcolsep}{4pt}
\begin{tabular}{@{}c*{3}{rrrr}@{}}
\toprule
&\multicolumn{4}{c}{Richardson}
&\multicolumn{4}{c}{Jacobi}
&\multicolumn{4}{c}{GS}\\
\cmidrule(lr){2-5}\cmidrule(lr){6-9}\cmidrule(lr){10-13}
$L$
& $N_{\rm stop}$ & $\bar\rho_{L^\infty}$ & $\bar\rho_{W^{1,1}}$ & $\bar\rho_{W^{1,\infty}}$
& $N_{\rm stop}$ & $\bar\rho_{L^\infty}$ & $\bar\rho_{W^{1,1}}$ & $\bar\rho_{W^{1,\infty}}$
& $N_{\rm stop}$ & $\bar\rho_{L^\infty}$ & $\bar\rho_{W^{1,1}}$ & $\bar\rho_{W^{1,\infty}}$\\
\midrule
2 & 34 & 0.5803 & 0.5932 & 0.6013 & 26 & 0.4910 & 0.5015 & 0.5055 & 24 & 0.4547 & 0.4597 & 0.4754 \\
3 & 38 & 0.6125 & 0.6326 & 0.6378 & 25 & 0.4766 & 0.5031 & 0.5093 & 22 & 0.4196 & 0.4419 & 0.4544 \\
4 & 37 & 0.6033 & 0.6262 & 0.6403 & 24 & 0.4617 & 0.4858 & 0.5071 & 20 & 0.3926 & 0.4225 & 0.4422 \\
5 & 33 & 0.5721 & 0.6004 & 0.6246 & 22 & 0.4281 & 0.4569 & 0.4896 & 18 & 0.3576 & 0.4001 & 0.4238 \\
6 & 30 & 0.5369 & 0.5676 & 0.6054 & 20 & 0.3881 & 0.4199 & 0.4667 & 16 & 0.3158 & 0.3715 & 0.3989 \\
7 & 26 & 0.4889 & 0.5211 & 0.5776 & 17 & 0.3335 & 0.3678 & 0.4400 & 14 & 0.2682 & 0.3375 & 0.3683 \\
8 & 22 & 0.4296 & 0.4632 & 0.5438 & 15 & 0.2870 & 0.3184 & 0.4124 & 13 & 0.2302 & 0.3096 & 0.3421 \\
\bottomrule
\end{tabular}
\end{table}
\FloatBarrier

As shown in Table~\ref{tab:smooth-levels}, the number of
$W$-cycles required to reach the prescribed tolerance decreases
from $26$ to $15$ for Jacobi and from $24$ to $13$ for GS as
$L$ increases from $2$ to $8$. For Richardson iteration,
$N_{\rm stop}$ initially increases from $34$ to $38$ and then
decreases steadily to $22$. These results indicate that, for the smooth model problem
considered here, the convergence of the $W$-cycle does not
deteriorate under mesh refinement, even with a fixed number
of pre-smoothing steps. 

We next investigate the effect of the number of pre-smoothing
steps on the convergence of the $W$-cycle. We fix $L=8$ and
take $\nu=5,10,20,40$ on each level $2\leq k\leq L$.
In addition to the three average reduction factors reported in
Table~\ref{tab:smooth-levels}, we also include $\bar\rho_{L^2}$
and $\bar\rho_{W^{1,2}}$ in Table~\ref{tab:smooth-steps}.
The stopping criterion remains unchanged.

\begin{table}[!htb]
\centering
\caption{Iteration counts and average reduction factors for
different numbers $\nu$ of pre-smoothing steps at $L=8$.}
\label{tab:smooth-steps}
\small
\begin{tabular}{@{}lrrrrrrr@{}}
\toprule
Smoother & $\nu$ & $N_{\rm stop}$
& $\bar\rho_{L^2}$ & $\bar\rho_{L^\infty}$
& $\bar\rho_{W^{1,1}}$ & $\bar\rho_{W^{1,2}}$
& $\bar\rho_{W^{1,\infty}}$ \\
\midrule
Richardson
 &  5 & 22 & 0.3856 & 0.4296 & 0.4632 & 0.4903 & 0.5438 \\
 & 10 & 12 & 0.1695 & 0.2085 & 0.2348 & 0.2634 & 0.3281 \\
 & 20 &  7 & 0.0450 & 0.0711 & 0.0772 & 0.0958 & 0.1547 \\
 & 40 &  5 & 0.0109 & 0.0229 & 0.0229 & 0.0312 & 0.0681 \\
\addlinespace[3pt]
Jacobi
 &  5 & 15 & 0.2444 & 0.2870 & 0.3184 & 0.3471 & 0.4124 \\
 & 10 &  9 & 0.0849 & 0.1133 & 0.1283 & 0.1527 & 0.2074 \\
 & 20 &  6 & 0.0188 & 0.0324 & 0.0345 & 0.0453 & 0.0802 \\
 & 40 &  4 & 0.0034 & 0.0084 & 0.0086 & 0.0126 & 0.0327 \\
\addlinespace[3pt]
GS
 &  5 & 13 & 0.2073 & 0.2302 & 0.3096 & 0.3115 & 0.3421 \\
 & 10 &  7 & 0.0491 & 0.0643 & 0.1026 & 0.1045 & 0.1334 \\
 & 20 &  5 & 0.0080 & 0.0152 & 0.0180 & 0.0229 & 0.0439 \\
 & 40 &  4 & 0.0022 & 0.0052 & 0.0056 & 0.0081 & 0.0194 \\
\bottomrule
\end{tabular}
\end{table}
\FloatBarrier

As shown in Table~\ref{tab:smooth-steps}, for all three
smoothers, both the number of $W$-cycles required to reach
the prescribed tolerance and the average reduction factors
in all five norms and seminorms decrease as $\nu$ increases.

We shall emphasize that the average reduction factors in
Tables~\ref{tab:smooth-levels} and~\ref{tab:smooth-steps}
correspond to the particular initial error $e^{(0)}=u_L$
and may therefore be considerably smaller than the
corresponding operator norms of $E_L$. This distinction
is particularly relevant in the $L^\infty$ norm for linear
elements, as illustrated by the numerical experiments in
Subsection~\ref{subsec:mg-maximum-norm}.

\subsection{Maximum-norm behavior of the multigrid \texorpdfstring{$W$}{W}-cycle}
\label{subsec:mg-maximum-norm}

We now investigate the largest possible amplification of the
maximum error in a single $W$-cycle over all nonzero initial
errors in $V_k$, namely, the operator norm
$\norm{E_k}_{L^\infty(\Omega)\to L^\infty(\Omega)}$.
Throughout this subsection, we use the second family of
triangulations described at the beginning of this section,
which coincides with that considered by
Reusken~\cite[Section~7]{MR1276706}. In particular, the
coarsest mesh consists of $2\times2$ congruent squares, each
divided into four triangles by its two diagonals, and
$h_k=2^{-k}$.

\medskip
\noindent\textit{Maximum-norm growth for linear elements.}
For linear elements, Remark~\ref{rem:w-cycle-lower} shows
that, for any fixed and sufficiently large number of
pre-smoothing steps,
\begin{equation*}
 \norm{E_k}_{L^\infty(\Omega)\to L^\infty(\Omega)}
 \simeq 1+|\log h_k|,
\end{equation*}
on this family of triangulations.
To examine this logarithmic growth numerically, we fix
$\nu=5$ and compute
$\norm{E_k}_{L^\infty(\Omega)\to L^\infty(\Omega)}$
for $k=3,\ldots,9$ and each of the three smoothers.

Since a piecewise linear function attains its maximum absolute
value at a vertex, we have
\[
 \norm{E_k}_{L^\infty(\Omega)\to L^\infty(\Omega)}
 =\norm{\mathbf E_k}_{\ell^\infty\to\ell^\infty}
 =\max_{1\leq i\leq\dim V_k}
   \norm{\mathbf E_k^\top\mathbf e_i}_{\ell^1},
\]
where $\mathbf e_i$ denotes the $i$th coordinate vector.
We compute the absolute row sums in blocks by applying
$\mathbf E_k^\top$ to the coordinate vectors without explicitly
assembling the full matrix.
For Richardson iteration, we solve the mass matrix systems
arising in the application of $\mathbf S_k^\top$ by eliminating
the unknowns at the square centers and applying a two-dimensional
discrete sine transform to the resulting systems on the
interior vertices of the square grid.
To reduce the computational cost, we exploit all symmetries
of the square for Richardson iteration and Jacobi.
For forward GS, we use only the reflection across $x=1/2$,
since nodes in the same horizontal row are uncoupled in the
stiffness matrix.

\begin{table}[!htb]
\centering
\caption{$L^\infty$ operator norms of $E_k$, their increments
under successive mesh refinements, and their ratios to
$1+|\log h_k|$ for linear elements with $\nu=5$.}
\label{tab:rows}
\small
\setlength{\tabcolsep}{3.5pt}
\begin{tabular}{@{}c*{3}{rrr}@{}}
\toprule
& \multicolumn{3}{c}{Richardson}
& \multicolumn{3}{c}{Jacobi}
& \multicolumn{3}{c}{GS} \\
\cmidrule(lr){2-4}\cmidrule(lr){5-7}\cmidrule(lr){8-10}
$h_k$
& Norm & Increment & Ratio
& Norm & Increment & Ratio
& Norm & Increment & Ratio \\
\midrule
$1/8$
& 1.9281 & \multicolumn{1}{c}{---} & 0.6261
& 1.5020 & \multicolumn{1}{c}{---} & 0.4878
& 1.5517 & \multicolumn{1}{c}{---} & 0.5039 \\
$1/16$
& 2.4024 & 0.4744 & 0.6368
& 1.8653 & 0.3633 & 0.4944
& 1.9371 & 0.3854 & 0.5135 \\
$1/32$
& 2.8631 & 0.4607 & 0.6411
& 2.2087 & 0.3434 & 0.4946
& 2.3042 & 0.3671 & 0.5160 \\
$1/64$
& 3.2967 & 0.4336 & 0.6390
& 2.5332 & 0.3245 & 0.4910
& 2.6671 & 0.3629 & 0.5170 \\
$1/128$
& 3.7121 & 0.4154 & 0.6343
& 2.8541 & 0.3210 & 0.4877
& 3.0295 & 0.3624 & 0.5177 \\
$1/256$
& 4.1218 & 0.4097 & 0.6298
& 3.1736 & 0.3194 & 0.4849
& 3.3930 & 0.3635 & 0.5184 \\
$1/512$
& 4.5281 & 0.4062 & 0.6256
& 3.4923 & 0.3187 & 0.4825
& 3.7555 & 0.3625 & 0.5188 \\
\bottomrule
\end{tabular}
\end{table}
\FloatBarrier

As shown in Table~\ref{tab:rows}, the increments in
$\norm{E_k}_{L^\infty(\Omega)\to L^\infty(\Omega)}$
are nearly constant on the finer meshes. Over the last
three refinements, the average increments are $0.4105$,
$0.3197$ and $0.3628$ for Richardson iteration, Jacobi
and GS, respectively. Since
$|\log h_k|-|\log h_{k-1}|=\log 2$, this behavior
indicates logarithmic growth in $h_k^{-1}$.
Moreover, for each of the three smoothers, the largest
ratio reported in Table~\ref{tab:rows} exceeds the smallest
by less than $3\%$ over all seven meshes. These results
are consistent with the two-sided estimate
\begin{equation*}
 \norm{E_k}_{L^\infty(\Omega)\to L^\infty(\Omega)}
 \simeq 1+|\log h_k|,
\end{equation*}
in Remark~\ref{rem:w-cycle-lower}. Furthermore, for damped Jacobi with $\nu=5$ and $h_k=1/16$,
direct assembly of $\mathbf E_k$ gives
\begin{equation*}
 \norm{E_k}_{a\to a}=0.5970,
 \qquad
 \norm{E_k}_{L^\infty(\Omega)\to L^\infty(\Omega)}=1.8653.
\end{equation*}
Thus, a single $W$-cycle can amplify the maximum error
even when it is contractive in the energy norm.

\medskip
\noindent\textit{Comparison with quadratic elements.}
Having observed the logarithmic growth of the maximum norm
of $E_k$ for linear elements, we next examine whether this
growth persists for quadratic elements.
For elements of degree $r\geq2$,
Theorem~\ref{theorem main multigrid}(i) guarantees
maximum-norm contraction with a sufficiently large number
of pre-smoothing steps independent of the mesh size.
We repeat the experiment in Table~\ref{tab:rows} using
quadratic elements on all levels, with damped Jacobi,
$\omega=0.2$ and $\nu=5$ for $k=2,\ldots,8$.

For quadratic elements, the maximum absolute value of a
finite element function need not be attained at a node,
making the direct evaluation of
$\norm{E_k}_{L^\infty(\Omega)\to L^\infty(\Omega)}$ computationally
expensive. We therefore compute the nodal operator norm
$\norm{\mathbf E_k}_{\ell^\infty\to\ell^\infty}$ using
the same procedure as in Table~\ref{tab:rows}. To relate the two operator norms, let
$\lambda_1,\lambda_2,\lambda_3$ denote the barycentric
coordinates on a triangle. The sum of the absolute values
of the six local quadratic Lagrange basis functions satisfies
\[
 \sum_{i=1}^3|\lambda_i(2\lambda_i-1)|
 +4\sum_{1\leq i<j\leq3}\lambda_i\lambda_j
 =1+2\sum_{\lambda_i<1/2}\lambda_i(1-2\lambda_i)
 \leq\frac53.
\]
Consequently,
\[
 \frac35\norm{\mathbf E_k}_{\ell^\infty\to\ell^\infty}
 \leq \norm{E_k}_{L^\infty(\Omega)\to L^\infty(\Omega)}
 \leq \frac53\norm{\mathbf E_k}_{\ell^\infty\to\ell^\infty}.
\]
This uniform equivalence allows us to examine the mesh
dependence of the $L^\infty$ operator norm through the
nodal operator norm.

\begin{table}[!htb]
\centering
\caption{Nodal operator norms and their increments for
quadratic elements with $\nu=5$ damped Jacobi pre-smoothing
steps. The last two columns give lower and upper bounds on
$\norm{E_k}_{L^\infty(\Omega)\to L^\infty(\Omega)}$, rounded downwards
and upwards, respectively.}
\label{tab:degrees}
\small
\begin{tabular}{@{}crrrr@{}}
\toprule
& \multicolumn{2}{c}{$\ell^\infty$ operator norm}
& \multicolumn{2}{c}{$L^\infty$ operator norm} \\
\cmidrule(lr){2-3}\cmidrule(lr){4-5}
$h_k$ & Norm & Increment & Lower bound & Upper bound \\
\midrule
$1/4$   & 1.3956 & \multicolumn{1}{c}{---} & 0.8373 & 2.3261 \\
$1/8$   & 1.6649 & 0.2692 & 0.9989 & 2.7749 \\
$1/16$  & 1.8175 & 0.1526 & 1.0904 & 3.0291 \\
$1/32$  & 1.8854 & 0.0679 & 1.1312 & 3.1423 \\
$1/64$  & 1.9081 & 0.0227 & 1.1448 & 3.1802 \\
$1/128$ & 1.9182 & 0.0101 & 1.1509 & 3.1971 \\
$1/256$ & 1.9229 & 0.0047 & 1.1537 & 3.2048 \\
\bottomrule
\end{tabular}
\end{table}
\FloatBarrier

Comparing Tables~\ref{tab:rows} and~\ref{tab:degrees},
we observe a clear distinction between linear and quadratic
elements. As $h_k$ decreases from $1/32$ to $1/256$, the
successive increments in the nodal operator norm for
quadratic elements decrease from $0.0227$ to $0.0101$
and then to $0.0047$, whereas the corresponding increments
for linear elements remain close to $0.32$. Over these
three refinements, the nodal operator norm increases by
only $2.0\%$ for quadratic elements, compared with
$43.7\%$ for linear elements. These results suggest that
the operator norm remains uniformly bounded under mesh
refinement for quadratic elements, consistent with the
absence of a logarithmic mesh factor in
Theorem~\ref{theorem main multigrid}(i).

We also observe that the lower bound for
$\norm{E_k}_{L^\infty(\Omega)\to L^\infty(\Omega)}$ exceeds one on the
five finest meshes in Table~\ref{tab:degrees}. Thus, even
for quadratic elements, five pre-smoothing steps are
insufficient to ensure contraction in the maximum norm.

\section{Conclusion}

In this paper, we have developed a unified framework for analyzing the
convergence of multigrid $W$-cycles in $L^p$ norms and
$W^{1,p}$ seminorms. For linear elements and the three
pre-smoothers considered here, the single logarithmic factor
in the maximum-norm estimates for both the two-grid method
and the full $W$-cycle is sharp on a particular family of
triangulations when the number of pre-smoothing steps is fixed
and sufficiently large. In this case, the optimal dependence of
the number of pre-smoothing steps on the mesh size for a
prescribed maximum-norm contraction factor remains open.

\appendix

\section{Estimates for Green's functions}
\label{appendix:Estimates for regularized Green's function}

In this appendix, we use the Dirichlet Green's function and its
regularizations to complete the proofs of the error and stability
estimates for the Ritz projection stated in Section~\ref{section 2}.

\subsection{The Dirichlet Green's function}
To obtain the $L^1$ endpoint estimate used in the proof of
\eqref{approximation 1}, we first estimate the second and third
derivatives of the Dirichlet Green's function $G(x,y)$ on annuli.
Throughout this appendix, for $y\in\Omega$ and $R>0$, we set
\[
D_R(y)=\Omega\cap\{x\in\mathbb R^d:R<|x-y|<2R\}.
\]

\begin{lemma}\label{lemma:green-annular}
For $m=2,3$, $y\in\Omega$ and $0<R\leq\mathrm{diam}(\Omega)$,
\begin{equation}\label{eq:green-annular}
 \int_{D_R(y)} |D_x^mG(x,y)|\,\mathrm dx
 \leq CR^{2-m},
\end{equation}
where the constant $C$ is independent of $y$ and $R$.
\end{lemma}

\begin{proof}
Let $\mathcal S$ denote the set of vertices of $\Omega$ for $d=2$
and the union of its closed edges for $d=3$. For $x\in D_R(y)$,
set
\begin{equation*}
 \rho(x)=\min\{R,\mathrm{dist}(x,\mathcal S)\}.
\end{equation*}
By the geometry of $\Omega$, we may choose $c>0$, depending only
on $\Omega$, sufficiently small that $B=B(x,c\rho(x))$ meets
at most one face of $\partial\Omega$ and $|z-y|\simeq R$
for all $z\in B$.

With $\alpha_0$ as in the introduction, it follows from
\cite[Proposition~4.1]{MR4748207} that
\begin{equation*}
 \seminorm{\nabla_xG(\cdot,y)}_{C^{0,\alpha_0}(B\cap\Omega)}
 \leq CR^{1-d-\alpha_0}.
\end{equation*}
For the corresponding H\"older estimates on convex polyhedra,
see also \cite[(1.4)]{MR2495783}.

By odd reflection across the boundary face, if necessary,
we extend $G(\cdot,y)$ to a harmonic function in $B$
such that the preceding H\"older estimate remains valid
on $B$ up to a constant factor. Applying the interior derivative estimates for harmonic functions
\cite[Section~2.2.3, Theorem~7]{Evans2010} to
$\nabla_xG(\cdot,y)-\nabla_xG(x,y)$, we obtain
\begin{align*}
 |D_x^mG(x,y)|
 &\leq C\rho(x)^{1-m}
       \norm{\nabla_xG(\cdot,y)-\nabla_xG(x,y)}_{L^\infty(B)}\\
 &\leq C\rho(x)^{1+\alpha_0-m}
       \seminorm{\nabla_xG(\cdot,y)}_{C^{0,\alpha_0}(B)}\\
 &\leq CR^{1-d-\alpha_0}\rho(x)^{1+\alpha_0-m}.
\end{align*}

To integrate this pointwise estimate, we decompose $D_R(y)$
into the sets
\begin{equation*}
 E_n=\{x\in D_R(y):2^{-n-1}R<\rho(x)\leq 2^{-n}R\},
 \qquad n\geq0.
\end{equation*}
For $0<t\leq R$, we have
\begin{equation*}
 \bigl|\{x\in D_R(y):\mathrm{dist}(x,\mathcal S)\leq t\}\bigr|
 \leq CR^{d-2}t^2.
\end{equation*}
Indeed, for $d=2$, $\mathcal S$ consists of finitely many
vertices, while for $d=3$, the total length of the edges in
$B(y,3R)$ is bounded by $CR$.
Taking $t=2^{-n}R$ for $n\geq1$ and using
$|E_0|\leq CR^d$, we obtain
\begin{equation*}
 |E_n|\leq C2^{-2n}R^d,\qquad n\geq0.
\end{equation*}
Since $\rho(x)\simeq 2^{-n}R$ on $E_n$, summing over $n$ yields
\begin{align*}
 \int_{D_R(y)}|D_x^mG(x,y)|\,\mathrm dx
 &\leq CR^{1-d-\alpha_0}
       \sum_{n=0}^\infty (2^{-n}R)^{1+\alpha_0-m}|E_n|\\
 &\leq CR^{2-m}
       \sum_{n=0}^\infty 2^{-n(3+\alpha_0-m)}\\
 &\leq CR^{2-m},
\end{align*}
where the last inequality follows from
$3+\alpha_0-m\geq\alpha_0>0$.
\end{proof}

In the following $L^1$ estimate, we use \eqref{eq:green-annular}
with $m=3$ to avoid a logarithmic factor when $r\geq2$.

\begin{lemma}\label{lem:ritz-source-gradient-L1}
For every $f\in L^1(\Omega)$, we have
\begin{equation*}
 \norm{\nabla(I-P_h)A^{-1}f}_{L^1(\Omega)}
 \leq Ch\ell_{r,h}\norm{f}_{L^1(\Omega)}.
\end{equation*}
\end{lemma}

\begin{proof}
For $y\in\Omega$, write $G_y=G(\cdot,y)$.
By \cite[Proposition~4.1]{MR4748207}, we have
\begin{equation*}
 |\nabla G_y(x)|\leq C|x-y|^{1-d},
 \qquad x\in\Omega\setminus\{y\}.
\end{equation*}
Together with the homogeneous Dirichlet boundary condition,
this gives $G_y\in W_0^{1,1}(\Omega)$ with
$\norm{\nabla G_y}_{L^1(\Omega)}\leq C$ uniformly in $y$.
Hence, by density and \eqref{W1p regularity}, the Green
representation
\begin{equation*}
 A^{-1}f=\int_\Omega G_y f(y)\,\mathrm dy
\end{equation*}
holds in $W_0^{1,1}(\Omega)$ for every $f\in L^1(\Omega)$.

Applying the Ritz stability estimate
\eqref{nabla Lp stability of Rh} and using
$P_h\Pi_h^rG_y=\Pi_h^rG_y$, we obtain
\begin{align*}
 \norm{\nabla(I-P_h)A^{-1}f}_{L^1(\Omega)}
 &\leq \int_\Omega
       \norm{\nabla(I-P_h)G_y}_{L^1(\Omega)}
       |f(y)|\,\mathrm dy\\
 &\leq C\int_\Omega
       \norm{\nabla(G_y-\Pi_h^rG_y)}_{L^1(\Omega)}
       |f(y)|\,\mathrm dy.
\end{align*}
It therefore suffices to show that
\begin{equation}\label{eq:interpolation of Green function}
 \norm{\nabla(G_y-\Pi_h^rG_y)}_{L^1(\Omega)}
 \leq Ch\ell_{r,h}
\end{equation}
uniformly in $y\in\Omega$.

Since the Scott--Zhang patches have diameter at most $Ch$,
we may choose $K\geq2$ sufficiently large that the patches
of all elements intersecting $B(y,Kh)$ are contained in
$B(y,2Kh)$. By the interpolation error estimate and the bounded overlap of the
patches, we have
\begin{align*}
 \norm{\nabla(G_y-\Pi_h^rG_y)}_{L^1(\Omega\cap B(y,Kh))}
 &\leq C\norm{\nabla G_y}_{L^1(\Omega\cap B(y,2Kh))}\\
 &\leq C\int_{B(y,2Kh)}|x-y|^{1-d}\,\mathrm dx
 \leq Ch.
\end{align*}

For $R=2^jKh$, $j\geq0$, the patches of all elements
intersecting $D_R(y)$ are likewise contained in
\begin{equation*}
 D_R^+(y)=\Omega\cap\{x\in\mathbb R^d:R/2<|x-y|<4R\}.
\end{equation*}
By
Lemma~\ref{lemma:green-annular}, we obtain, for
$2\leq m\leq\min\{r+1,3\}$,
\begin{align*}
 \norm{\nabla(G_y-\Pi_h^rG_y)}_{L^1(D_R(y))}
 &\leq Ch^{m-1}\norm{D^mG_y}_{L^1(D_R^+(y))}\\
 &\leq Ch^{m-1}R^{2-m}.
\end{align*}
In the last step, we used the fact that $D_R^+(y)$ is,
up to a set of measure zero, the union of $D_{R/2}(y)$,
$D_R(y)$ and $D_{2R}(y)$.

For $r=1$, taking $m=2$ gives a bound of $Ch$ on each
of the at most $C\ell_{1,h}$ nonempty annuli.
For $r\geq2$, we take $m=3$ and have
\begin{equation*}
 \sum_{j=0}^\infty \frac{h^2}{2^jKh}\leq Ch.
\end{equation*}
Combining the annular bounds with the estimate on
$\Omega\cap B(y,Kh)$ yields
\eqref{eq:interpolation of Green function},
which completes the proof.
\end{proof}

\subsection{Regularized Green's functions}

In this subsection, we prove the error estimates
\eqref{eq:green-ritz-errors} for the regularized Green's
functions and the maximum-norm stability estimate
\eqref{Lp stability of Rh} for the Ritz projection.

We retain the notation of Subsection~\ref{subsec:green-functions}
and write $\delta=\delta_{x_0}^h$ for brevity.
Let $\mathcal T_H$ be as in
Lemma~\ref{lemma finite element approximation of regularized Green's functions}. Set $R_j=2^jKH$ for $j\geq0$ and
$\Omega_0=\Omega\cap B(x_0,R_0)$.
For simplicity, we write
\begin{equation*}
 D_j=D_{R_j}(x_0),\qquad D_j^+=D_{R_j}^+(x_0).
\end{equation*}
We choose $K$ sufficiently large so that the Scott--Zhang
patches of all elements in $\mathcal T_H$ meeting $D_j$
are contained in $D_j^+$ and
\begin{equation*}
 |x-y|\simeq R_j,\qquad x\in D_j^+,\quad y\in T_0.
\end{equation*}

For the subsequent analysis, we need an $H^2$ estimate
for $g_0$ and an $H^1$ estimate for $g_1$.
By \eqref{W2p regularity result} with $p=2$, the energy
estimate for $g_1$ and \eqref{eq:property of delta}, we have
\begin{equation}\label{eq:green-near-energy}
 \norm{D^2g_0}_{L^2(\Omega)}
 +\norm{\nabla g_1}_{L^2(\Omega)}
 \leq C\norm{\delta}_{L^2(\Omega)}
 \leq Ch^{-d/2},
\end{equation}
where we used
$\norm{\partial_i\delta}_{H^{-1}(\Omega)}
\leq\norm{\delta}_{L^2(\Omega)}$.

\begin{proof}[Proof of Lemma~\ref{lemma finite element approximation of regularized Green's functions}.]
Applying Lemma~\ref{lem:ritz-source-gradient-L1} on
$\mathcal T_H$ with $f=\delta$ and using
\eqref{eq:property of delta}, we obtain
\begin{equation*}
 \norm{\nabla(g_0-P_Hg_0)}_{L^1(\Omega)}
 \leq CH\ell_{r,H}\norm{\delta}_{L^1(\Omega)}
 \leq Ch\ell_{r,h}.
\end{equation*}

For $g_1$, we employ the dyadic decomposition argument
used in \cite[proof of Theorem~2]{MR2495783}.
Combining \eqref{eq:green-near-energy} with the H\"older
estimate for the mixed derivatives of $G$ in
\cite[Proposition~4.1]{MR4748207}, we obtain
\begin{align*}
 \norm{\nabla(g_1-\Pi_H^r g_1)}_{L^1(\Omega_0)}
 &\leq CH^{d/2}\norm{\nabla g_1}_{L^2(\Omega)}
 \leq C,\\
 \norm{\nabla(g_1-\Pi_H^r g_1)}_{L^1(D_j)}
 &\leq CR_j^d H^{\alpha_0}
       \seminorm{\nabla g_1}_{C^{0,\alpha_0}(D_j^+)}
 \leq C\left(\frac{H}{R_j}\right)^{\alpha_0}.
\end{align*}
Consequently, by the Ritz stability estimate
\eqref{nabla Lp stability of Rh},
\begin{align*}
 \norm{\nabla(g_1-P_Hg_1)}_{L^1(\Omega)}
 &\leq C\norm{\nabla(g_1-\Pi_H^r g_1)}_{L^1(\Omega)}\\
 &\leq C+C\sum_{j=0}^\infty
          \left(\frac{H}{R_j}\right)^{\alpha_0}
 \leq C,
\end{align*}
which completes the proof.
\end{proof}

\begin{proof}[Proof of \eqref{Lp stability of Rh}.]
Let $v\in H_0^1(\Omega)\cap L^\infty(\Omega)$ and take
$\mathcal T_H=\mathcal T_h$ in the above decomposition.
By \eqref{eq:property of delta} and Galerkin orthogonality,
we have the identity
\begin{equation*}
 P_hv(x_0)=(P_hv,\delta)
 =a(v,P_hg_0)
 =(v,\delta)-a(v,(I-P_h)g_0).
\end{equation*}
Using elementwise integration by parts, the trace inequality
\cite[Lemma~12.15]{ErnGuermond2021} and the inverse
inequality, we obtain
\begin{align*}
 |P_hv(x_0)|
 &\leq C\norm{v}_{L^\infty(\Omega)}
 \Bigl(1+h^{-1}\norm{\nabla(I-P_h)g_0}_{L^1(\Omega)}
 +\norm{D_h^2(I-P_h)g_0}_{L^1(\Omega)}\Bigr)\\
 &\leq C\norm{v}_{L^\infty(\Omega)}
 \Bigl(1+h^{-1}\norm{\nabla(I-\Pi_h^r)g_0}_{L^1(\Omega)}
 +\norm{D_h^2(I-\Pi_h^r)g_0}_{L^1(\Omega)}\Bigr),
\end{align*}
where $D_h^2$ denotes the elementwise Hessian.
In the last step, we also used \eqref{nabla Lp stability of Rh}
and the identity $(I-P_h)=(I-P_h)(I-\Pi_h^r)$.
It therefore suffices to prove
\begin{equation}\label{eq:g0-interpolation-combined}
 \norm{\nabla(I-\Pi_h^r)g_0}_{L^1(\Omega)}
 +h\norm{D_h^2(I-\Pi_h^r)g_0}_{L^1(\Omega)}
 \leq Ch\ell_{r,h}.
\end{equation}

On $\Omega_0$, the Cauchy--Schwarz inequality, the
interpolation error estimates
and \eqref{eq:green-near-energy} give
\begin{align*}
 &\norm{\nabla(I-\Pi_h^r)g_0}_{L^1(\Omega_0)}
 +h\norm{D_h^2(I-\Pi_h^r)g_0}_{L^1(\Omega_0)}\\
 &\quad\leq Ch^{1+d/2}\norm{D^2g_0}_{L^2(\Omega)}
 \leq Ch.
\end{align*}
For each $y\in T_0$, the enlarged annulus $D_j^+$ can be
covered by a fixed number of annuli $D_R(y)$ with
$R\simeq R_j$. Thus, by the Green representation and \eqref{eq:green-annular},
we have, for $m=2,3$,
\begin{align}
 \norm{D^m g_0}_{L^1(D_j^+)}
 &\leq \int_{T_0}
       \norm{D_x^mG(\cdot,y)}_{L^1(D_j^+)}
       |\delta(y)|\,\mathrm dy \notag\\
 &\leq CR_j^{2-m}\norm{\delta}_{L^1(T_0)}
 \leq CR_j^{2-m}.
 \label{eq:green-far-derivatives}
\end{align}
Taking $m=\min\{r+1,3\}$ and applying the interpolation error estimates,
we deduce
\begin{align*}
 &\norm{\nabla(I-\Pi_h^r)g_0}_{L^1(D_j)}
 +h\norm{D_h^2(I-\Pi_h^r)g_0}_{L^1(D_j)}\\
 &\quad\leq Ch^{m-1}\norm{D^m g_0}_{L^1(D_j^+)}
 \leq Ch^{m-1}R_j^{2-m}.
\end{align*}

For $r=1$, we sum over at most $C\ell_{1,h}$ nonempty
annuli. For $r\geq2$, we use
$\sum_{j=0}^\infty h^2R_j^{-1}\leq Ch$.
Combining these estimates with the estimate on $\Omega_0$
proves \eqref{eq:g0-interpolation-combined} and hence
\eqref{Lp stability of Rh} upon taking the supremum
over $x_0$ in element interiors.
\end{proof}

\section{Gradient estimates for the resolvent}
\label{appendix:resolvent-proofs}

In this appendix we prove the continuous resolvent estimates of
Theorem~\ref{theorem resolvent gradient} and their discrete analogues
in Lemma~\ref{lem discrete res}.

\subsection{The continuous resolvent}
\label{appendix:continuous-resolvent}

\begin{proof}[Proof of Theorem~\ref{theorem resolvent gradient}.]
Set $u=\mathcal R(\lambda)v$ and
$\rho=(1+|\lambda|)^{-1/2}$. Applying
\cite[(4.1)]{MR3470741} with angle $\theta/2$ at $p=1,\infty$
and using the Riesz--Thorin interpolation theorem and the identity
$Au=\lambda u-v$, we get
\begin{equation}\label{eq:continuous-scalar-resolvent}
 \rho^{-2}\norm{u}_{L^p(\Omega)}
 +\norm{Au}_{L^p(\Omega)}
 \leq C_\theta\norm{v}_{L^p(\Omega)},
 \qquad 1\leq p\leq\infty.
\end{equation}
For $\lambda=0$, this follows directly from
\eqref{W1p regularity}.

\medskip
\noindent\textit{Proof of \eqref{resolvent gradient 1}.}
We first assume that $v\in L^\infty(\Omega)$. Then
\eqref{W1p regularity} and \eqref{eq:continuous-scalar-resolvent}
imply that $u\in W_0^{1,\infty}(\Omega)$.

For any $x\in\Omega$, let
$\eta\in C_0^\infty(\mathbb R^d)$ be a real-valued
cutoff function satisfying
\begin{equation*}
 \eta\equiv1\quad\text{on }B_\rho(x),\qquad
 \mathrm{supp}(\eta)\subset B_{2\rho}(x),\qquad
 |D^j\eta|\leq C_j\rho^{-j},\quad j\geq0.
\end{equation*}
By \cite[Proposition~1, (7)--(8)]{Fromm1993Green}, the Green
function satisfies
\begin{equation*}
 |\nabla_xG(x,y)|\leq C|x-y|^{1-d},\qquad
 |\nabla_y\nabla_xG(x,y)|\leq C|x-y|^{-d}.
\end{equation*}
The identity
\begin{equation*}
 -\Delta(\eta u)
 =\eta Au-2\nabla\eta\cdot\nabla u-u\Delta\eta
\end{equation*}
in the Green representation for $\eta u$, together with integration by parts, yields
\begin{align*}
 \partial_i u(x)
 &=\int_\Omega \eta\,\partial_{x_i}G(x,y)Au\,\mathrm dy\\
 &\quad+\int_\Omega u
 \bigl(2\nabla\eta\cdot\nabla_y\partial_{x_i}G(x,y)
 +\partial_{x_i}G(x,y)\Delta\eta\bigr)\,\mathrm dy.
\end{align*}
Here we have used the fact that $u$ has zero trace and
$\eta$ is constant in a neighborhood of $x$.
Since $|x-y|\simeq\rho$ on the support of the derivatives
of $\eta$, it follows that
\begin{equation}\label{eq:local-resolvent-gradient}
 |\partial_i u(x)|
 \leq C\int_{\Omega\cap B_{3\rho}(x)}
 \bigl(|x-y|^{1-d}|Au(y)|
 +\rho^{-d-1}|u(y)|\bigr)\,\mathrm dy.
\end{equation}
Applying Young's convolution inequality and
\eqref{eq:continuous-scalar-resolvent}, we obtain
\begin{align*}
 \norm{\nabla u}_{L^p(\Omega)}
 &\leq C\bigl(\rho\norm{Au}_{L^p(\Omega)}
 +\rho^{-1}\norm{u}_{L^p(\Omega)}\bigr)\\
 &\leq C_\theta\rho\norm{v}_{L^p(\Omega)}.
\end{align*}
For $1\leq p<\infty$, the estimate extends to all
$v\in L^p(\Omega)$ by density.
This proves \eqref{resolvent gradient 1}.

\medskip
\noindent\textit{Proof of \eqref{con 1,p to 1,p}.}
We first show that for any $v\in W_0^{1,p}(\Omega)$ and
$0<\rho\leq1$, there exists $w\in C_c^\infty(\Omega)$ such that
\begin{equation}\label{eq:resolvent-smooth-approximation}
 \rho^{-1}\norm{v-w}_{L^p(\Omega)}
 +\norm{\nabla w}_{L^p(\Omega)}
 +\rho\norm{D^2w}_{L^p(\Omega)}
 \leq C\norm{\nabla v}_{L^p(\Omega)}.
\end{equation}
To this end, fix a ball $B_R(x_*)\subset\Omega$, extend $v$
by zero outside $\Omega$ and set
\begin{equation*}
 b=1-\rho/2,\qquad
 v_b(x)=v(x_*+b^{-1}(x-x_*)).
\end{equation*}
By the convexity of $\Omega$,
\begin{equation*}
 \mathrm{dist}(\mathrm{supp}(v_b),\partial\Omega)
 \geq (1-b)R=\rho R/2.
\end{equation*}
Moreover, integrating along the line segment from $x$ to
$x_*+b^{-1}(x-x_*)$ and using $b\geq1/2$, we have
\begin{align*}
 \norm{v-v_b}_{L^p(\mathbb R^d)}
 &\leq C\int_1^{b^{-1}}r^{-d/p}\,\mathrm dr
 \norm{\nabla v}_{L^p(\Omega)}
 \leq C\rho\norm{\nabla v}_{L^p(\Omega)},\\
 \norm{\nabla v_b}_{L^p(\mathbb R^d)}
 &=b^{d/p-1}\norm{\nabla v}_{L^p(\Omega)}
 \leq C\norm{\nabla v}_{L^p(\Omega)}.
\end{align*}
Let $w=\varphi_{\rho R/4}*v_b$, where $\varphi_\varepsilon$
is a standard mollifier supported in $B_\varepsilon(0)$.
Then $w\in C_c^\infty(\Omega)$ and the standard mollification
estimates give
\begin{equation*}
 \rho^{-1}\norm{v_b-w}_{L^p(\Omega)}
 +\norm{\nabla w}_{L^p(\Omega)}
 +\rho\norm{D^2w}_{L^p(\Omega)}
 \leq C\norm{\nabla v_b}_{L^p(\mathbb R^d)}.
\end{equation*}
Combining these estimates yields
\eqref{eq:resolvent-smooth-approximation} with a constant
independent of $p$ and $\rho$.

Returning to $\rho=(1+|\lambda|)^{-1/2}$, we write
\begin{equation*}
 \lambda u
 =\lambda\mathcal R(\lambda)(v-w)
 +w+\mathcal R(\lambda)Aw.
\end{equation*}
By \eqref{resolvent gradient 1} and
\eqref{eq:resolvent-smooth-approximation}, we obtain
\begin{align*}
 |\lambda|\norm{\nabla u}_{L^p(\Omega)}
 &\leq C_\theta\rho\bigl(
 |\lambda|\norm{v-w}_{L^p(\Omega)}
 +\norm{Aw}_{L^p(\Omega)}\bigr)
 +\norm{\nabla w}_{L^p(\Omega)}\\
 &\leq C_\theta(1+|\lambda|\rho^2)
 \norm{\nabla v}_{L^p(\Omega)}
 \leq C_\theta\norm{\nabla v}_{L^p(\Omega)}.
\end{align*}
On the other hand, \eqref{resolvent gradient 1} and
Poincar\'e's inequality imply that
\begin{equation*}
 \norm{\nabla u}_{L^p(\Omega)}
 \leq C_\theta\norm{\nabla v}_{L^p(\Omega)}.
\end{equation*}
Combining the last two estimates with
\eqref{eq:continuous-scalar-resolvent} proves
\eqref{con 1,p to 1,p}.

\medskip
\noindent\textit{Proof of \eqref{con 2,p to 1,p}.}
Let $E(s)=e^{-sA}$ denote the Dirichlet heat semigroup
with kernel $K(s,x,y)$. We first establish the estimate
\begin{equation*}
 \norm{D^2E(s)f}_{L^p(\Omega)}
 \leq Cs^{-1}\norm{f}_{L^p(\Omega)},
 \qquad s>0,\quad 1\leq p\leq2.
\end{equation*}
For $p=1$, since $\Omega$ is convex,
\cite[Propositions~4.15 and~4.16]{DuongEtAl2013Hardy}
yield, by letting the exclusion radius in (4.45) therein
tend to zero,
\begin{equation*}
 \sup_{y\in\Omega}\int_\Omega
 |D_x^2K(s,x,y)|\,\mathrm dx\leq Cs^{-1}.
\end{equation*}
For $p=2$, the estimate follows from
\eqref{W2p regularity result} and the spectral theorem.
The Riesz--Thorin interpolation theorem then gives the
desired estimate uniformly for $1\leq p\leq2$.

We next derive a corresponding estimate for
$g\in W_0^{1,p}(\Omega)$.
For $0<s\leq1$, let $w$ be the smooth approximation of $g$
in \eqref{eq:resolvent-smooth-approximation} with
$\rho=s^{1/2}$. By the $L^p$ contractivity of $E(s)$
(see \cite[(2.4)]{DuongEtAl2013Hardy}) and the identity
\begin{equation*}
 (I-E(s))w=\int_0^s E(r)Aw\,\mathrm dr,
\end{equation*}
we obtain
\begin{align*}
 \norm{(I-E(s))g}_{L^p(\Omega)}
 &\leq 2\norm{g-w}_{L^p(\Omega)}
 +s\norm{Aw}_{L^p(\Omega)}\\
 &\leq Cs^{1/2}\norm{\nabla g}_{L^p(\Omega)}.
\end{align*}
For $s>1$, the same estimate follows directly from
the $L^p$ contractivity of $E(s)$ and Poincar\'e's inequality.
Consequently, by the semigroup property,
\begin{align*}
 \norm{D^2(E(s)-E(2s))g}_{L^p(\Omega)}
 &\leq Cs^{-1}\norm{(I-E(s))g}_{L^p(\Omega)}\\
 &\leq Cs^{-1/2}\norm{\nabla g}_{L^p(\Omega)}.
\end{align*}
Replacing $s$ by $2^js$ and summing over $j\geq0$, we obtain
\begin{align*}
 \norm{D^2E(s)g}_{L^p(\Omega)}
 &\leq C\sum_{j=0}^\infty(2^js)^{-1/2}
 \norm{\nabla g}_{L^p(\Omega)}\\
 &\leq Cs^{-1/2}\norm{\nabla g}_{L^p(\Omega)}.
\end{align*}
Here $D^2E(2^js)g$ tends to zero in $L^p(\Omega)$
by the first semigroup estimate.

Finally, since $Au=\lambda u-v$, it follows from
\eqref{con 1,p to 1,p} and Poincar\'e's inequality that
$u,Au\in W_0^{1,p}(\Omega)$ and
\begin{equation*}
 \rho^{-2}\norm{\nabla u}_{L^p(\Omega)}
 +\norm{\nabla Au}_{L^p(\Omega)}
 \leq C_\theta\norm{\nabla v}_{L^p(\Omega)}.
\end{equation*}
Using the identity
\begin{equation*}
 u=E(\rho^2)u+\int_0^{\rho^2}E(s)Au\,\mathrm ds
\end{equation*}
and applying the preceding semigroup estimate to $u$ and
$Au$, we obtain
\begin{align*}
 \norm{D^2u}_{L^p(\Omega)}
 &\leq C\rho^{-1}\norm{\nabla u}_{L^p(\Omega)}
 +C\int_0^{\rho^2}s^{-1/2}\,\mathrm ds
 \norm{\nabla Au}_{L^p(\Omega)}\\
 &\leq C_\theta\rho\norm{\nabla v}_{L^p(\Omega)}.
\end{align*}
The semigroup identity holds first for smooth data and
extends to $v\in W_0^{1,p}(\Omega)$ by density.
Combining this estimate with \eqref{con 1,p to 1,p}
and Poincar\'e's inequality proves \eqref{con 2,p to 1,p}
and completes the proof.
\end{proof}

\subsection{The discrete resolvent}
\label{appendix:discrete-resolvent}

\begin{proof}[Proof of Lemma~\ref{lem discrete res}.]
Set $u_h=\mathcal R_h(\lambda)v_h$ and
$\rho=(1+|\lambda|)^{-1/2}$.
It follows from Lemma~\ref{lemma:discrete resolvent estimate}
and the identity $A_hu_h=\lambda u_h-v_h$ that
\begin{equation}\label{eq:discrete-scalar-resolvent}
 \rho^{-2}\norm{u_h}_{L^p(\Omega)}
 +\norm{A_hu_h}_{L^p(\Omega)}
 \leq C_\theta\norm{v_h}_{L^p(\Omega)},
 \qquad 1\leq p\leq\infty.
\end{equation}

\medskip
\noindent\textit{Proof of \eqref{discrete res W1infty}.}
For $\rho<4h$, the inverse inequality and
\eqref{eq:discrete-scalar-resolvent} give
\begin{equation*}
 \norm{\nabla u_h}_{L^p(\Omega)}
 \leq Ch^{-1}\norm{u_h}_{L^p(\Omega)}
 \leq C_\theta\rho\norm{v_h}_{L^p(\Omega)}.
\end{equation*}
For $\rho\geq4h$, we proceed by establishing the discrete
analogue of \eqref{eq:local-resolvent-gradient}.

Fix $x$ in the interior of $T_0\in\mathcal T_h$ and set
$g=-g_{1,i}^x$ and $g_h=P_hg$, where $g_{1,i}^x$ is defined
in Subsection~\ref{subsec:green-functions}.
By Galerkin orthogonality and \eqref{eq:property of delta},
\begin{equation*}
 a(z_h,g_h)=a(z_h,g)
 =(\partial_i z_h,\delta_x^h)
 =\partial_i z_h(x),
 \qquad z_h\in V_h.
\end{equation*}
We first derive the following pointwise estimates for $g_h$,
\begin{equation}\label{eq:discrete-green-size}
 |\nabla g_h(y)|\leq C(h+|x-y|)^{-d},\qquad
 |g_h(y)|\leq C(h+|x-y|)^{1-d}.
\end{equation}
Indeed, \cite[Proposition~4.3]{MR4748207} gives
$\norm{\nabla g}_{L^\infty(\Omega)}\leq Ch^{-d}$.
For $|x-y|>2h$, the Green representation for $g$,
together with \cite[Proposition~1, (8)]{Fromm1993Green}
and \eqref{eq:property of delta}, yields
\begin{equation*}
 |\nabla g(y)|
 \leq C\int_{T_0}|y-z|^{-d}|\delta_x^h(z)|\,\mathrm dz
 \leq C|x-y|^{-d}.
\end{equation*}
Moreover, by \cite[(4.1), (4.3) and Proposition~4.4]{MR4748207},
there exists $\gamma>0$ such that
\begin{equation*}
 |\nabla(g-g_h)(y)|
 \leq Ch^\gamma(h+|x-y|)^{-d-\gamma}.
\end{equation*}
Combining these estimates establishes the gradient bound
in \eqref{eq:discrete-green-size}.
To estimate $g_h$ itself, we integrate this bound along
the ray from $y$ away from $x$ to $\partial\Omega$.
Since $\Omega$ is convex and $g_h$ vanishes on
$\partial\Omega$, we obtain
\begin{equation*}
 |g_h(y)|
 \leq C\int_0^\infty(h+|x-y|+s)^{-d}\,\mathrm ds
 \leq C(h+|x-y|)^{1-d}.
\end{equation*}

Let $\eta$ be the cutoff function used in the proof of
\eqref{resolvent gradient 1} and let $I_h^r$ denote the
nodal Lagrange interpolation operator of degree $r$.
Since $\eta\equiv1$ on $T_0$, we have
$I_h^r(\eta u_h)=u_h$ on $T_0$. Consequently,
\begin{align*}
 \partial_i u_h(x)
 &=a(I_h^r(\eta u_h),g_h)\\
 &=(A_hu_h,I_h^r(\eta g_h))
 +a(I_h^r(\eta u_h),g_h)-a(u_h,I_h^r(\eta g_h)).
\end{align*}
Note that $\mathrm{supp}(I_h^r(\eta g_h))\subset B_{3\rho}(x)$
and that $h+|x-y|$ is comparable at any two points of
the same element. Thus, the local $L^\infty$ stability
of $I_h^r$ and \eqref{eq:discrete-green-size} imply that
\begin{equation*}
 |I_h^r(\eta g_h)(y)|
 \leq C(h+|x-y|)^{1-d}
 \leq C|x-y|^{1-d}.
\end{equation*}
The first term is therefore bounded by
\begin{equation*}
 |(A_hu_h,I_h^r(\eta g_h))|
 \leq C\int_{\Omega\cap B_{3\rho}(x)}
 |x-y|^{1-d}|A_hu_h(y)|\,\mathrm dy.
\end{equation*}

To estimate the remaining two terms, we first bound the
errors introduced by nodal interpolation.
For any $z_h\in V_h$, the superapproximation estimate
\cite[Theorem~1]{Brenner2020} with $m=\ell=n=1$ gives
\begin{equation}\label{eq:localized-product}
 \norm{\nabla(I_h^r(\eta z_h)-\eta z_h)}_{L^2(T)}
 \leq Ch\bigl(
 \rho^{-1}\norm{\nabla z_h}_{L^2(T)}
 +\rho^{-2}\norm{z_h}_{L^2(T)}\bigr).
\end{equation}
The interpolation error vanishes on every element where
$\eta$ is constant. Each of the remaining elements lies
in $B_{3\rho}(x)\setminus B_{\rho/2}(x)$, on which
\eqref{eq:discrete-green-size} yields
\begin{equation*}
 \norm{\nabla g_h}_{L^\infty(T)}
 +\rho^{-1}\norm{g_h}_{L^\infty(T)}
 \leq C\rho^{-d}.
\end{equation*}
Hence, \eqref{eq:localized-product} and the inverse
inequality imply that
\begin{align*}
 \norm{\nabla(I_h^r(\eta u_h)-\eta u_h)}_{L^2(T)}
 &\leq C\rho^{-1}\norm{u_h}_{L^2(T)},\\
 \norm{\nabla(I_h^r(\eta g_h)-\eta g_h)}_{L^2(T)}
 &\leq Ch\rho^{-d-1}|T|^{1/2}.
\end{align*}
Applying the Cauchy--Schwarz inequality on each element
and using the inverse inequality, we obtain
\begin{align*}
 &|a(I_h^r(\eta u_h)-\eta u_h,g_h)|
 +|a(u_h,I_h^r(\eta g_h)-\eta g_h)|\\
 &\quad\leq C\rho^{-d-1}
 \sum_{T\subset B_{3\rho}(x)}
 |T|^{1/2}\norm{u_h}_{L^2(T)}\\
 &\quad\leq C\rho^{-d-1}
 \int_{\Omega\cap B_{3\rho}(x)}|u_h(y)|\,\mathrm dy.
\end{align*}

As in the proof of \eqref{resolvent gradient 1},
integration by parts gives
\begin{align*}
 &a(\eta u_h,g_h)-a(u_h,\eta g_h)\\
 &\quad=\int_\Omega u_h
 \bigl(2\nabla\eta\cdot\nabla g_h
 +g_h\Delta\eta\bigr)\,\mathrm dy,
\end{align*}
which admits the same bound by
\eqref{eq:discrete-green-size} and the properties of $\eta$.
Combining the above estimates yields
\eqref{eq:local-resolvent-gradient} with $u$ and $Au$
replaced by $u_h$ and $A_hu_h$, respectively.
The remainder of the proof follows that of
\eqref{resolvent gradient 1}, with
\eqref{eq:discrete-scalar-resolvent} in place of
\eqref{eq:continuous-scalar-resolvent}.

\medskip
\noindent\textit{Proof of \eqref{discrete res W1p to W1p}.}
We first establish a discrete counterpart of
\eqref{eq:resolvent-smooth-approximation}.
For any $0<\rho\leq1$, let $w\in C_c^\infty(\Omega)$ be
the smooth approximation of $v_h$ in
\eqref{eq:resolvent-smooth-approximation} and set $w_h=Q_hw$.
Since $Q_h\Pi_h^rw=\Pi_h^rw$, the gradient stability
\eqref{nabla Lp stability of Qh} and the Scott--Zhang
approximation estimate \cite[(4.3)]{ScottZhang90} give
\begin{equation*}
 \norm{\nabla(w-w_h)}_{L^p(\Omega)}
 \leq C\norm{\nabla(w-\Pi_h^rw)}_{L^p(\Omega)}
 \leq Ch\norm{D^2w}_{L^p(\Omega)}.
\end{equation*}
To estimate $A_hw_h$, we note that for any
$\phi\in L^{p'}(\Omega)$,
\begin{align*}
 (A_hw_h,\phi)
 &=a(w_h,Q_h\phi)\\
 &=(-\Delta w,Q_h\phi)+a(w_h-w,Q_h\phi).
\end{align*}
By \eqref{Lp stability of Qh} and the inverse inequality,
\begin{equation*}
 \norm{Q_h\phi}_{L^{p'}(\Omega)}
 +h\norm{\nabla Q_h\phi}_{L^{p'}(\Omega)}
 \leq C\norm{\phi}_{L^{p'}(\Omega)}.
\end{equation*}
It follows by duality that
\begin{equation*}
 \norm{A_hw_h}_{L^p(\Omega)}
 \leq C\norm{D^2w}_{L^p(\Omega)}.
\end{equation*}
In view of $v_h-w_h=Q_h(v_h-w)$, this estimate, together
with Lemma~\ref{lemma stability} and
\eqref{eq:resolvent-smooth-approximation}, yields
\begin{equation*}
 \rho^{-1}\norm{v_h-w_h}_{L^p(\Omega)}
 +\norm{\nabla w_h}_{L^p(\Omega)}
 +\rho\norm{A_hw_h}_{L^p(\Omega)}
 \leq C\norm{\nabla v_h}_{L^p(\Omega)}.
\end{equation*}

Taking $\rho=(1+|\lambda|)^{-1/2}$ and using the identity
\begin{equation*}
 \lambda u_h
 =\lambda\mathcal R_h(\lambda)(v_h-w_h)
 +w_h+\mathcal R_h(\lambda)A_hw_h,
\end{equation*}
we deduce \eqref{discrete res W1p to W1p} from the preceding
estimate and \eqref{discrete res W1infty} by the same argument
as in the proof of \eqref{con 1,p to 1,p}.
\end{proof}

\section{Proof of \eqref{W1-sp error}}
\label{app:ritz-interpolation}

\begin{proof}
Set $X_0=L^1(\Omega)$, $X_1=W_0^{1,1}(\Omega)$ and
$e=u-P_hu$. For simplicity, write
$K(\rho,v)=K(\rho,v;X_0,X_1)$.
Let $\alpha$ be the H\"older exponent in
\cite[Proposition~4.1]{MR4748207} and fix
$\beta\in(\alpha_0,\alpha)$.

For $0<\rho<h$, Poincar\'e's inequality and the
$W^{1,1}$ stability of the Ritz projection
\eqref{nabla Lp stability of Rh} give
\begin{equation*}
 K(\rho,e)
 \leq \rho\norm{e}_{X_1}
 \leq C\rho\norm{\nabla u}_{L^1(\Omega)}.
\end{equation*}

For $\rho\geq h$, we estimate $K(\rho,e)$ by duality.
Since
\begin{equation*}
 \min\{1,\rho\}\norm{v}_{X_0}
 \leq K(\rho,v)\leq\norm{v}_{X_0},
 \qquad v\in X_0,
\end{equation*}
$K(\rho,\cdot)$ defines an equivalent norm on $X_0$.
The Hahn--Banach theorem therefore ensures the existence
of $\phi\in L^\infty(\Omega)$ such that
\begin{equation*}
 K(\rho,e)=|(e,\phi)|,\qquad
 |(v,\phi)|\leq K(\rho,v),\quad v\in X_0.
\end{equation*}

Set $z=A^{-1}\phi$ and let $I_h$ denote the continuous
piecewise affine nodal interpolation operator on
$\mathcal T_h$. By \eqref{W1p regularity},
$z\in W_0^{1,\infty}(\Omega)$ and hence $I_hz\in V_h$.
Moreover, the variational identity $(v,\phi)=a(v,z)$
extends to all $v\in X_1$ by density.
Galerkin orthogonality and \eqref{nabla Lp stability of Rh}
then yield
\begin{align*}
 K(\rho,e)
 &=|a(e,z-I_hz)|\\
 &\leq C\norm{\nabla u}_{L^1(\Omega)}
 \norm{\nabla(z-I_hz)}_{L^\infty(\Omega)}.
\end{align*}

To estimate the interpolation error, we first derive a
local H\"older estimate for $\nabla z$.
For $x,x'\in\Omega$ with $0<a=|x-x'|\leq h$ and
$1\leq i\leq d$, set
\begin{equation*}
 \Psi(y)=\partial_{x_i}G(x,y)-\partial_{x'_i}G(x',y).
\end{equation*}
Since $\Psi$ is real-valued, the Green representation for $z$
and the choice of $\phi$ imply that
\begin{equation*}
 |\partial_i z(x)-\partial_i z(x')|
 =|(\Psi,\phi)|\leq K(\rho,\Psi).
\end{equation*}
Let $\chi\in C_c^\infty(\mathbb R^d)$ be a cutoff function
satisfying $0\leq\chi\leq1$,
$\chi\equiv1$ on $B_{2\rho}(x)$,
$\mathrm{supp}(\chi)\subset B_{4\rho}(x)$ and
$|\nabla\chi|\leq C\rho^{-1}$.
We estimate the two terms in the decomposition
$\Psi=\chi\Psi+(1-\chi)\Psi$ separately.

On $\Omega\cap B_{2a}(x)$, the pointwise gradient estimate
in \cite[Proposition~4.1]{MR4748207} gives
\begin{equation*}
 \int_{\Omega\cap B_{2a}(x)}|\Psi(y)|\,\mathrm dy
 \leq C\int_{\Omega\cap B_{2a}(x)}
 \bigl(|x-y|^{1-d}+|x'-y|^{1-d}\bigr)\,\mathrm dy
 \leq Ca.
\end{equation*}
For $R=|x-y|\geq2a$, we have $|x'-y|\simeq R$.
The H\"older estimates for the first and mixed derivatives
of the Green function in the same proposition therefore
imply that
\begin{equation*}
 |\Psi(y)|\leq Ca^\beta R^{1-d-\beta},\qquad
 |\nabla_y\Psi(y)|\leq Ca^\beta R^{-d-\beta}.
\end{equation*}
Since $a\leq h\leq\rho$, integration of the first bound
yields
\begin{align*}
 \norm{\chi\Psi}_{L^1(\Omega)}
 &\leq Ca+Ca^\beta\int_{2a}^{4\rho}r^{-\beta}\,\mathrm dr\\
 &\leq Ca^\beta\rho^{1-\beta}.
\end{align*}
On the other hand, $|\nabla\chi|\leq CR^{-1}$ on
$\mathrm{supp}(\nabla\chi)$. Consequently,
\begin{align*}
 \norm{\nabla_y((1-\chi)\Psi)}_{L^1(\Omega)}
 &\leq Ca^\beta\int_{2\rho}^\infty
 r^{-1-\beta}\,\mathrm dr\\
 &\leq Ca^\beta\rho^{-\beta}.
\end{align*}

Note that $(1-\chi)\Psi\in W_0^{1,1}(\Omega)=X_1$ by the
choice of $\chi$ and the homogeneous Dirichlet boundary
condition on $G$. Poincar\'e's inequality and the preceding
estimates thus give
\begin{align*}
 K(\rho,\Psi)
 &\leq \norm{\chi\Psi}_{X_0}
 +\rho\norm{(1-\chi)\Psi}_{X_1}\\
 &\leq Ca^\beta\rho^{1-\beta}.
\end{align*}
It follows that
\begin{equation*}
 |\nabla z(x)-\nabla z(x')|
 \leq C|x-x'|^\beta\rho^{1-\beta},
 \qquad |x-x'|\leq h.
\end{equation*}

Since $I_h$ reproduces affine functions, subtracting
the first-order Taylor polynomial of $z$ at the barycenter
of each element and scaling to the reference element
yields
\begin{equation*}
 \norm{\nabla(z-I_hz)}_{L^\infty(\Omega)}
 \leq Ch^\beta\rho^{1-\beta}.
\end{equation*}
Thus, for $\rho\geq h$,
\begin{equation*}
 K(\rho,e)
 \leq Ch^\beta\rho^{1-\beta}
 \norm{\nabla u}_{L^1(\Omega)}.
\end{equation*}

Finally, splitting the interpolation integral at $\rho=h$,
we obtain
\begin{align*}
 \norm{e}_{(X_0,X_1)_{1-\alpha_0,1}}
 &=\int_0^\infty
 \rho^{\alpha_0-2}K(\rho,e)\,\mathrm d\rho\\
 &\leq C\norm{\nabla u}_{L^1(\Omega)}
 \left(
 \int_0^h\rho^{\alpha_0-1}\,\mathrm d\rho
 +h^\beta\int_h^\infty
 \rho^{\alpha_0-\beta-1}\,\mathrm d\rho
 \right)\\
 &\leq C\left(
 \frac{1}{\alpha_0}+\frac{1}{\beta-\alpha_0}
 \right)h^{\alpha_0}\norm{\nabla u}_{L^1(\Omega)}.
\end{align*}
This proves \eqref{W1-sp error}.
\end{proof}
\section{Verification of the smoothing property}
\label{app:other-smoothers}

In this appendix we verify Assumption~\ref{ass:smoothing} for
Richardson iteration, damped Jacobi, and damped forward Gauss--Seidel.

\subsection{Matrix representations and resolvent estimates}
\label{subsec:other-splittings}

Fix $2\leq k\leq L$ and write $h=h_k$.
Let $\mathbf M_k$ and $\mathbf K_k$ denote the mass and
stiffness matrices with respect to the standard nodal Lagrange
basis of $V_k$, with an arbitrary ordering of the interior
nodes. Set
\begin{equation*}
 M=h^{-d}\mathbf M_k,\qquad K=h^{-d}\mathbf K_k,
\end{equation*}
and denote by $D$ and $K_{\rm low}$ the diagonal and strictly
lower triangular parts of $K$, respectively.

The error-propagation operators of the three smoothers can
be written in the unified form
\begin{equation*}
 S_k=I-\omega h^2B,\qquad B=W^{-1}K,
\end{equation*}
where
\begin{equation*}
 W=
 \begin{cases}
 M, &\text{for Richardson iteration},\\
 h^2D, &\text{for damped Jacobi},\\
 h^2(D+K_{\rm low}), &\text{for damped forward Gauss--Seidel}.
 \end{cases}
\end{equation*}
Here $\omega>0$ is a sufficiently small fixed damping
parameter. For Richardson iteration, the step size is
$\omega h^2$. For Gauss--Seidel, damping is applied to the
correction obtained after a complete forward sweep, as in
\cite[(5.5)]{MR1276706}.
Throughout this appendix, the constants may depend on $\omega$.

We identify each $v_k\in V_k$ with its vector $\mathbf v$
of interior nodal values and set
\begin{equation*}
 \norm{\mathbf v}_{p,h}
 =h^{d/p}\norm{\mathbf v}_{\ell^p},\qquad
 (\mathbf v,\mathbf w)_h
 =h^d\sum_i v_i\overline{w_i}.
\end{equation*}
By reference-element scaling and the equivalence of norms
on the space of polynomials of fixed degree,
\begin{equation*}
 \norm{\mathbf v}_{p,h}\simeq\norm{v_k}_{L^p(\Omega)},
 \qquad 1\leq p\leq\infty,
\end{equation*}
with constants independent of $p$ and $h$.
Moreover,
\begin{equation*}
 (M\mathbf v,\mathbf v)_h=\norm{v_k}_{L^2(\Omega)}^2,
 \qquad
 (K\mathbf v,\mathbf v)_h=\norm{\nabla v_k}_{L^2(\Omega)}^2.
\end{equation*}
Since $A_k=M^{-1}K$ in these coordinates, we have
\begin{equation*}
 I-S_k=\omega h^2W^{-1}MA_k,\qquad
 A_k=M^{-1}WB.
\end{equation*}
The following lemma provides the uniform matrix bounds
needed to exploit these identities.

\begin{lemma}\label{lem:other-matrices}
For $F\in\{M,W\}$ and $1\leq p\leq\infty$, we have
\begin{equation*}
 \norm{F\mathbf v}_{p,h}+\norm{F^{-1}\mathbf v}_{p,h}
 \leq C\norm{\mathbf v}_{p,h},
\end{equation*}
where $C$ is independent of $k$, $p$ and the ordering
of the nodes.
\end{lemma}

\begin{proof}
The entries of $F$ are uniformly bounded and vanish whenever
the corresponding nodes are at a distance greater than $Ch$.
By quasi-uniformity, each row and column contains at most
$C$ nonzero entries. Thus the absolute row and column sums
of $F$ are uniformly bounded, which proves the estimate for
$F$ at $p=1,\infty$ and hence for all $1\leq p\leq\infty$
by interpolation.

To estimate $F^{-1}$, we first note that
\begin{equation*}
 \mathrm{Re}\,(F\mathbf v,\mathbf v)_h
 \geq c\norm{\mathbf v}_{2,h}^2.
\end{equation*}
For $M$ and $h^2D$, this follows from the nodal norm
equivalence and $K_{ii}\simeq h^{-2}$, respectively.
For $W=h^2(D+K_{\rm low})$, the same bound follows from
the identity
\begin{equation*}
 W+W^*=h^2(D+K)
\end{equation*}
and the positive definiteness of $K$.

Consequently, for a sufficiently small fixed $\mu>0$,
\begin{align*}
 \norm{(I-\mu F)\mathbf v}_{2,h}^2
 &\leq (1-2c\mu+C\mu^2)\norm{\mathbf v}_{2,h}^2\\
 &\leq q^2\norm{\mathbf v}_{2,h}^2
\end{align*}
with some $0<q<1$ independent of $h$ and the nodal ordering.
In particular, each row and column of $(I-\mu F)^j$ has
$\ell^2$ norm at most $q^j$.

By the locality of $F$, the nonzero entries in each row
or column of $(I-\mu F)^j$ correspond to nodes within
a distance $Cjh$ of the associated node. There are at most
$C(1+j)^d$ such nodes. The Cauchy--Schwarz inequality
therefore gives
\begin{equation*}
 \norm{(I-\mu F)^j\mathbf v}_{p,h}
 \leq C(1+j)^{d/2}q^j\norm{\mathbf v}_{p,h},
 \qquad p=1,\infty.
\end{equation*}
Since
\begin{equation*}
 F^{-1}=\mu\sum_{j=0}^\infty(I-\mu F)^j,
\end{equation*}
summing over $j\geq0$ proves the endpoint estimates for
$F^{-1}$. Interpolation completes the proof.
\end{proof}

The identity $I-S_k=\omega h^2W^{-1}MA_k$ and
Lemma~\ref{lem:other-matrices} immediately imply
\eqref{eq:other-smoother-correction}.
In view of $A_k=M^{-1}WB$, it remains to show that
\begin{equation*}
 \norm{B^jS_k^\nu\mathbf v}_{p,h}
 \leq C(\nu h^2)^{-j}\norm{\mathbf v}_{p,h},
 \qquad j=0,1,
\end{equation*}
in order to establish \eqref{eq:other-smoother-powers}.
The Cauchy integral formula for matrix functions
\cite[Definition~1.11]{Higham2008} gives
\begin{equation}\label{eq:other-cauchy-formula}
 B^jS_k^\nu
 =\frac{1}{2\pi i}\int_\Gamma
 z^j(1-\omega h^2z)^\nu(zI-B)^{-1}\,\mathrm dz,
 \qquad j=0,1,
\end{equation}
where $\Gamma$ is a positively oriented simple closed contour
enclosing the spectrum of $B$.

We therefore turn to the resolvent estimates for $B$.
For Richardson iteration, $B$ represents $A_k$, whose
resolvent has already been estimated in
Lemma~\ref{lemma:discrete resolvent estimate}.
We shall derive a bound valid for all three smoothers.
Since the absolute row and column sums of $K$ are bounded
by $Ch^{-2}$, Lemma~\ref{lem:other-matrices} ensures the
existence of a constant $R_*>0$ such that
\begin{equation*}
 \norm{B\mathbf v}_{p,h}
 \leq \frac{R_*}{2}h^{-2}\norm{\mathbf v}_{p,h},
 \qquad 1\leq p\leq\infty.
\end{equation*}

\begin{lemma}\label{lem:other-resolvent}
There exists $\theta\in(0,\pi/2)$, independent of $k$
and the nodal ordering, such that for all $z\neq0$
satisfying $|\arg z|\geq\theta$ or $|z|\geq R_*h^{-2}$,
\begin{equation}\label{eq:other-split-resolvent}
 \norm{(zI-B)^{-1}\mathbf f}_{p,h}
 \leq C|z|^{-1}\norm{\mathbf f}_{p,h},
 \qquad 1\leq p\leq\infty.
\end{equation}
The constant $C$ is independent of $k$, $p$, $z$ and
the nodal ordering.
\end{lemma}

\begin{proof}
For $|z|\geq R_*h^{-2}$, the estimate
\begin{equation*}
 \norm{z^{-1}B}_{p,h\to p,h}\leq1/2
\end{equation*}
and the Neumann series for $(I-z^{-1}B)^{-1}$ immediately
give \eqref{eq:other-split-resolvent}.

For the remaining case, set $L_z=K-zW$.
Since
\begin{equation*}
 (zI-B)^{-1}=-L_z^{-1}W,
\end{equation*}
it suffices by Lemma~\ref{lem:other-matrices} to bound
the absolute row and column sums of $L_z^{-1}$ by
$C|z|^{-1}$. We proceed in three steps.

\medskip
\noindent\textit{Step 1. Unweighted estimates.}
The boundedness and coercivity of $W$ established in the
proof of Lemma~\ref{lem:other-matrices} imply that
\begin{equation*}
 |\arg(W\mathbf v,\mathbf v)_h|\leq\phi,
 \qquad \mathbf v\neq0,
\end{equation*}
for some fixed $\phi\in(0,\pi/2)$.
Choose $\theta\in(\phi,\pi/2)$ and assume throughout the
rest of the proof that $0<|z|\leq R_*h^{-2}$ and
$|\arg z|\geq\theta$.

Since $z(W\mathbf v,\mathbf v)_h$ forms an angle of at
least $\theta-\phi$ with the positive real axis and
$(K\mathbf v,\mathbf v)_h\geq0$, we have
\begin{equation*}
 |(L_z\mathbf v,\mathbf v)_h|
 \geq c\bigl(\norm{\nabla v_k}_{L^2(\Omega)}^2
 +|z|\norm{\mathbf v}_{2,h}^2\bigr).
\end{equation*}
In particular, $L_z$ is invertible.
Testing $L_z\mathbf v=\mathbf f$ with $\mathbf v$ and
using $K\mathbf v=\mathbf f+zW\mathbf v$, we obtain
\begin{equation}\label{eq:other-pencil-l2}
 |z|\norm{\mathbf v}_{2,h}
 +|z|^{1/2}\norm{\nabla v_k}_{L^2(\Omega)}
 +\norm{K\mathbf v}_{2,h}
 \leq C\norm{\mathbf f}_{2,h}.
\end{equation}

To pass from the $L^2$ estimate to a maximum-norm estimate,
we establish the discrete Gagliardo--Nirenberg inequality
\begin{equation}\label{eq:other-nodal-gn}
 \norm{\mathbf v}_{\infty,h}
 \leq C\norm{\mathbf v}_{2,h}^{1-d/4}
 \norm{K\mathbf v}_{2,h}^{d/4}.
\end{equation}
For $t>0$, set $T_t=(tI+A_k)^{-1}=-\mathcal R_k(-t)$.
By \eqref{discrete res Linfty} and
\eqref{discrete res W1infty},
\begin{equation*}
 \norm{T_tf_k}_{L^p(\Omega)}
 +t^{-1/2}\norm{\nabla T_tf_k}_{L^p(\Omega)}
 \leq Ct^{-1}\norm{f_k}_{L^p(\Omega)},
 \qquad f_k\in V_k.
\end{equation*}
For $(p,q)=(2,4)$ and $(4,\infty)$, the
Gagliardo--Nirenberg inequality
\cite[(2.2)]{Nirenberg1959} applied to the zero extension
of $T_tf_k$ gives
\begin{align*}
 \norm{T_tf_k}_{L^q(\Omega)}
 &\leq C\norm{T_tf_k}_{L^p(\Omega)}^{1-d/4}
 \norm{\nabla T_tf_k}_{L^p(\Omega)}^{d/4}\\
 &\leq Ct^{-1+d/8}\norm{f_k}_{L^p(\Omega)}.
\end{align*}
Combining these two estimates yields
\begin{equation*}
 \norm{T_t^2f_k}_{L^\infty(\Omega)}
 \leq Ct^{-2+d/4}\norm{f_k}_{L^2(\Omega)}.
\end{equation*}
Since $\frac{\mathrm d}{\mathrm dt}T_t=-T_t^2$ and
$T_t\to0$ as $t\to\infty$, it follows that
\begin{align*}
 \norm{T_tf_k}_{L^\infty(\Omega)}
 &\leq\int_t^\infty
 \norm{T_s^2f_k}_{L^\infty(\Omega)}\,\mathrm ds\\
 &\leq Ct^{-1+d/4}\norm{f_k}_{L^2(\Omega)},
\end{align*}
where we have used $d<4$.
Taking $f_k=(tI+A_k)v_k$ and recalling that
$A_k=M^{-1}K$, we deduce from
Lemma~\ref{lem:other-matrices} and the nodal norm
equivalence that
\begin{equation*}
 \norm{\mathbf v}_{\infty,h}
 \leq Ct^{-1+d/4}
 \bigl(t\norm{\mathbf v}_{2,h}
 +\norm{K\mathbf v}_{2,h}\bigr).
\end{equation*}
Choosing $t=\norm{K\mathbf v}_{2,h}/\norm{\mathbf v}_{2,h}$
for $\mathbf v\neq0$ proves \eqref{eq:other-nodal-gn}.

\medskip
\noindent\textit{Step 2. Exponentially weighted estimates.}
Let $x_i$ denote the position of node $i$ and let
$\mathbf e$ be a coordinate unit vector of either sign.
For $\eta>0$ with $\eta h\leq1$, define the diagonal matrix
$D_\eta$ by
\begin{equation*}
 (D_\eta)_{ii}=\exp(\eta\mathbf e\cdot x_i).
\end{equation*}
We first show that
\begin{align}
 \norm{(D_\eta W D_\eta^{-1}-W)\mathbf v}_{2,h}
 &\leq C\eta h\norm{\mathbf v}_{2,h},
 \label{eq:other-mass-comm}\\
 \norm{(D_\eta K D_\eta^{-1}-K)\mathbf v}_{2,h}
 &\leq C\bigl(\eta\norm{\nabla v_k}_{L^2(\Omega)}
 +\eta^2\norm{\mathbf v}_{2,h}\bigr).
 \label{eq:other-stiffness-comm}
\end{align}
Estimate \eqref{eq:other-mass-comm} follows directly from
the uniform bounds on the absolute row and column sums of
$W$ and the fact that
\begin{equation*}
 |e^{\eta\mathbf e\cdot(x_i-x_j)}-1|
 \leq C\eta h
 \qquad\text{whenever }W_{ij}\neq0.
\end{equation*}

For \eqref{eq:other-stiffness-comm}, we include the boundary
columns of the scaled stiffness matrix in each interior
row $i$, with $v_j=0$ at the boundary nodes.
Since the unconstrained finite element space contains all
affine functions and the interior nodal basis function
$\varphi_i$ has zero trace, we have
\begin{equation*}
 \sum_jK_{ij}(x_i-x_j)
 =-h^{-d}\int_\Omega\nabla\varphi_i\,\mathrm dx=0.
\end{equation*}
This cancellation allows us to express the first-order
term in the Taylor expansion of the exponential in terms
of differences of nodal values. More precisely, writing
\begin{equation*}
 e^{\eta\mathbf e\cdot(x_i-x_j)}-1
 =\eta\mathbf e\cdot(x_i-x_j)+r_{ij},
 \qquad |r_{ij}|\leq C\eta^2h^2
\end{equation*}
for $K_{ij}\neq0$, we obtain
\begin{align*}
 \bigl((D_\eta K D_\eta^{-1}-K)\mathbf v\bigr)_i
 &=\eta\sum_jK_{ij}\mathbf e\cdot(x_i-x_j)(v_j-v_i)\\
 &\quad+\sum_jK_{ij}r_{ij}v_j.
\end{align*}
The second term is bounded in the nodal $L^2$ norm by
$C\eta^2\norm{\mathbf v}_{2,h}$, since
$|K_{ij}r_{ij}|\leq C\eta^2$ and each row and column
contains at most $C$ nonzero entries.

For the first term, note that
$|K_{ij}\mathbf e\cdot(x_i-x_j)|\leq Ch^{-1}$.
Moreover, reference-element scaling gives
\begin{equation*}
 h^d\sum_i\sum_{j\sim i}|v_j-v_i|^2
 \leq Ch^2\norm{\nabla v_k}_{L^2(\Omega)}^2,
\end{equation*}
where $j\sim i$ means that nodes $i$ and $j$ belong
to a common element. The Cauchy--Schwarz inequality
therefore bounds the nodal $L^2$ norm of the first term
by $C\eta\norm{\nabla v_k}_{L^2(\Omega)}$.
This proves \eqref{eq:other-stiffness-comm}.

We now choose $\eta=\varepsilon|z|^{1/2}$ with
$\varepsilon>0$ sufficiently small that
$\eta h\leq\varepsilon\sqrt{R_*}\leq1$.
It follows from \eqref{eq:other-mass-comm},
\eqref{eq:other-stiffness-comm} and
\eqref{eq:other-pencil-l2} that
\begin{align*}
 &\norm{(D_\eta L_zD_\eta^{-1}-L_z)\mathbf v}_{2,h}\\
 &\quad\leq C\bigl(
 \eta\norm{\nabla v_k}_{L^2(\Omega)}
 +(\eta^2+|z|\eta h)\norm{\mathbf v}_{2,h}\bigr)\\
 &\quad\leq C\bigl(
 \varepsilon+\varepsilon^2+\varepsilon\sqrt{R_*}
 \bigr)\norm{L_z\mathbf v}_{2,h}\\
 &\quad\leq \tfrac12\norm{L_z\mathbf v}_{2,h}.
\end{align*}
Consequently, the solution of
$D_\eta L_zD_\eta^{-1}\mathbf v=\mathbf f$ satisfies
\begin{equation*}
 \norm{L_z\mathbf v}_{2,h}\leq2\norm{\mathbf f}_{2,h}.
\end{equation*}
Combining \eqref{eq:other-pencil-l2} with
\eqref{eq:other-nodal-gn}, we arrive at
\begin{equation}\label{eq:other-weighted-max}
 \norm{D_\eta L_z^{-1}D_\eta^{-1}\mathbf f}_{\infty,h}
 \leq C|z|^{-1+d/4}\norm{\mathbf f}_{2,h}.
\end{equation}
The same estimate holds with $L_z$ replaced by
$L_z^*=K-\overline zW^*$, since $W^*$ satisfies the same
boundedness, coercivity and locality properties as $W$.

\medskip
\noindent\textit{Step 3. Row and column sums.}
For each fixed row $i$, taking the supremum over
$\norm{\mathbf f}_{2,h}\leq1$ in
\eqref{eq:other-weighted-max} yields
\begin{equation*}
 \left(
 h^{-d}\sum_j|(L_z^{-1})_{ij}|^2
 e^{2\eta\mathbf e\cdot(x_i-x_j)}
 \right)^{1/2}
 \leq C|z|^{-1+d/4}.
\end{equation*}
For any $i$ and $j$, at least one of the $2d$ coordinate
directions $\mathbf e$ satisfies
\begin{equation*}
 \mathbf e\cdot(x_i-x_j)\geq |x_i-x_j|/\sqrt d.
\end{equation*}
Summing the squares of the preceding weighted estimates
over these directions, we obtain
\begin{equation*}
 \left(
 h^{-d}\sum_j|(L_z^{-1})_{ij}|^2
 e^{2\eta|x_i-x_j|/\sqrt d}
 \right)^{1/2}
 \leq C|z|^{-1+d/4}.
\end{equation*}
By quasi-uniformity and $\eta h\leq1$, the number of nodes
in $B_{(m+1)/\eta}(x_i)$ is bounded by
$C(m+1)^d(\eta h)^{-d}$ for every integer $m\geq0$.
Hence,
\begin{equation*}
 h^d\sum_j e^{-2\eta|x_i-x_j|/\sqrt d}
 \leq C\eta^{-d}\sum_{m=0}^\infty
 (m+1)^d e^{-2m/\sqrt d}
 \leq C\eta^{-d}.
\end{equation*}
An application of the Cauchy--Schwarz inequality now gives
\begin{align*}
 \sum_j|(L_z^{-1})_{ij}|
 &\leq C|z|^{-1+d/4}
 \left(h^d\sum_j e^{-2\eta|x_i-x_j|/\sqrt d}\right)^{1/2}\\
 &\leq C|z|^{-1+d/4}\eta^{-d/2}
 \leq C|z|^{-1}.
\end{align*}
The corresponding bound for the column sums follows
by applying the same argument to $(L_z^*)^{-1}$.
Thus $L_z^{-1}$ is bounded in the nodal $L^1$ and
$L^\infty$ norms by $C|z|^{-1}$.
Interpolation, together with Lemma~\ref{lem:other-matrices}
and the identity $(zI-B)^{-1}=-L_z^{-1}W$, proves
\eqref{eq:other-split-resolvent}.
\end{proof}

\subsection{Verification of the smoothing property}
\label{subsec:verification-smoothing}

We now combine the resolvent estimate in
Lemma~\ref{lem:other-resolvent} with the integral
representation \eqref{eq:other-cauchy-formula} to verify
Assumption~\ref{ass:smoothing}.

\begin{lemma}\label{lem:other-powers}
For Richardson iteration, damped Jacobi and damped forward
Gauss--Seidel with a sufficiently small fixed damping
parameter $\omega>0$, the estimates
\eqref{eq:other-smoother-correction} and
\eqref{eq:other-smoother-powers} hold for every
$1\leq q\leq\infty$ and every integer $\nu\geq1$.
\end{lemma}

\begin{proof}
Since \eqref{eq:other-smoother-correction} has already
been established in Subsection~\ref{subsec:other-splittings},
it remains to prove \eqref{eq:other-smoother-powers}.

Let $\theta\in(0,\pi/2)$ be as in
Lemma~\ref{lem:other-resolvent} and choose $\omega>0$
such that
\begin{equation*}
 \omega R_*<\cos\theta.
\end{equation*}
In nodal coordinates, this choice of $\omega$ also yields
the bound used in Remark~\ref{rem:two-grid-fixed-steps},
\begin{equation*}
 \norm{I-S_k}_{\ell^q\to\ell^q}
 \leq \frac{\omega R_*}{2}<\frac12, \qquad 1\leq q\leq\infty.
\end{equation*}

In \eqref{eq:other-cauchy-formula}, we take
$\Gamma=\Gamma_1\cup\Gamma_2\cup\Gamma_3$ to be the
positively oriented contour consisting of
\begin{align*}
 \Gamma_1&=\left\{te^{\pm i\theta}:
 \frac{R_*}{2\nu h^2}\leq t\leq\frac{R_*}{h^2}\right\},\\
 \Gamma_2&=\left\{z:|z|=\frac{R_*}{h^2},
                \ |\arg z|\leq\theta\right\},\\
 \Gamma_3&=\left\{z:|z|=\frac{R_*}{2\nu h^2},
                \ |\arg z|\geq\theta\right\}.
\end{align*}
Since $B$ is invertible, Lemma~\ref{lem:other-resolvent}
implies that
\begin{equation*}
 \sigma(B)\subset
 \{z\in\mathbb C:|\arg z|<\theta,\ 0<|z|<R_*h^{-2}\}.
\end{equation*}
Thus $\Gamma$ encloses the spectrum of $B$, and
\eqref{eq:other-split-resolvent} holds along $\Gamma$.

By \eqref{eq:other-cauchy-formula} and
\eqref{eq:other-split-resolvent}, for $j=0,1$,
\begin{align*}
 \norm{B^jS_k^\nu\mathbf v}_{q,h}
 &\leq C\norm{\mathbf v}_{q,h}
 \int_\Gamma |z|^{j-1}|1-\omega h^2z|^\nu
 \,|\mathrm dz|\\
 &\leq C(\nu h^2)^{1-j}\norm{\mathbf v}_{q,h}
 \int_\Gamma |1-\omega h^2z|^\nu\,|\mathrm dz|,
\end{align*}
where the last inequality follows from
$|z|\geq R_*/(2\nu h^2)$ on $\Gamma$.
It therefore suffices to show that
\begin{equation}\label{eq:other-contour-integral}
 \int_\Gamma |1-\omega h^2z|^\nu\,|\mathrm dz|
 \leq C(\nu h^2)^{-1}.
\end{equation}

For $z\in\Gamma_1\cup\Gamma_2$, we have
$|\arg z|\leq\theta$ and
$\omega h^2|z|\leq\omega R_*<\cos\theta$.
Consequently,
\begin{align*}
 |1-\omega h^2z|^2
 &\leq 1-2\omega h^2|z|\cos\theta
 +\omega^2h^4|z|^2\\
 &\leq 1-\omega h^2|z|\cos\theta
 \leq e^{-\omega h^2|z|\cos\theta}.
\end{align*}
It follows that
\begin{equation*}
 |1-\omega h^2z|^\nu
 \leq e^{-c\nu h^2|z|},
 \qquad c=\tfrac12\omega\cos\theta>0.
\end{equation*}
Integration along $\Gamma_1$ and $\Gamma_2$ gives
\begin{align*}
 \int_{\Gamma_1\cup\Gamma_2}
 |1-\omega h^2z|^\nu\,|\mathrm dz|
 &\leq 2\int_0^\infty e^{-c\nu h^2t}\,\mathrm dt
 +2\theta R_*h^{-2}e^{-c\nu R_*}\\
 &\leq C(\nu h^2)^{-1}.
\end{align*}
On the remaining arc $\Gamma_3$,
\begin{equation*}
 |1-\omega h^2z|^\nu
 \leq\left(1+\frac{\omega R_*}{2\nu}\right)^\nu
 \leq e^{\omega R_*/2}.
\end{equation*}
Since the length of $\Gamma_3$ is at most
$\pi R_*/(\nu h^2)$, we conclude that
\begin{equation*}
 \int_{\Gamma_3}|1-\omega h^2z|^\nu\,|\mathrm dz|
 \leq C(\nu h^2)^{-1}.
\end{equation*}
This proves \eqref{eq:other-contour-integral} and hence
\begin{equation*}
 \norm{B^jS_k^\nu\mathbf v}_{q,h}
 \leq C(\nu h^2)^{-j}\norm{\mathbf v}_{q,h},
 \qquad j=0,1.
\end{equation*}
Finally, the identity $A_k=M^{-1}WB$,
Lemma~\ref{lem:other-matrices} and the nodal norm
equivalence yield \eqref{eq:other-smoother-powers}
and complete the proof.
\end{proof}

\bibliographystyle{abbrv}
\setlength{\bibsep}{5pt plus 1pt minus 1pt}
\bibliography{references}
\end{document}